\documentclass[10pt]{amsart}
\usepackage[utf8]{inputenc}
\usepackage[english]{babel}
\usepackage{amsmath,amsfonts,amssymb,amsthm}
\usepackage{mathtools}

\usepackage[hyphens]{url}
\usepackage{hyperref}
\hypersetup{
 hidelinks,
 pdftitle={Fluctuations of the lattice point enumerator of Gaussian polytopes
 },
 pdfauthor={Javier Mart\'in Go\~ni, Joscha Prochno}
}

\newtheorem{theorem}{Theorem}[section]
\newtheorem{lemma}{Lemma}[section]
\newtheorem{proposition}{Proposition}[section]
\newtheorem{cor}{Corollary}[section]
\theoremstyle{definition}
\newtheorem{definition}{Definition}[section]
\theoremstyle{remark}
\newtheorem{remark}{Remark}[section]

\newcommand{\R}{\mathbb R}
\newcommand{\Z}{\mathbb Z}

\newcommand{\E}{\mathbb E}
\renewcommand{\P}{\mathbb P}
\DeclareMathOperator{\conv}{conv}
\DeclareMathOperator{\vol}{Vol}
\DeclareMathOperator{\var}{Var}
\DeclareMathOperator{\cov}{Cov}
\newcommand{\ind}{\mathbf 1}
\newcommand{\normalerror}{\Delta_{\mathrm N}}
\DeclarePairedDelimiter{\norm}{\lVert}{\rVert}
\DeclarePairedDelimiter{\ceil}{\lceil}{\rceil}
\DeclarePairedDelimiter{\floor}{\lfloor}{\rfloor}
\numberwithin{equation}{section}

\begin{document}

\title[Fluctuations of the lattice point enumerator of Gaussian polytopes]{Fluctuations of the lattice point enumerator of Gaussian polytopes}
\author[J. Mart\'in Go\~ni]{Javier Mart\'in Go\~ni}
\address{Technische Universit\"at Berlin, Institut f\"ur Mathematik,
Stra{\ss}e des 17. Juni 136,
10623 Berlin, Germany}
\email{j.martin@unizar.es, j.martin.goni@tu-berlin.de}
\author[J. Prochno]{Joscha Prochno}
\address{University of Passau. Faculty of Computer Sciences and Mathematics. Innstrasse 41, 94032 Passau, Germany.}
\email{Joscha.Prochno@uni-passau.de}


\begin{abstract}
Let $K_n$ be the convex hull of $n$ independent standard Gaussian points
in $\R^d$, and let $G_d(K_n)=\#(K_n\cap\Z^d)$ be its lattice point
enumerator. For every fixed $d\geq4$, we prove a central limit theorem
for $G_d(K_n)$ with Kolmogorov error at most
$C_d(\log n)^{-(d-2)/4}(\log\log n)^d$. For $d\geq5$ we determine
the order of the variance,
\[
 \var G_d(K_n)\asymp_d(\log n)^{(d-2)/2}.
\]
In dimension four the upper and lower bounds for the variance agree
up to a power of the iterated logarithm.

\medskip
\noindent
In all dimensions $d\geq4$ we obtain
\[
 \E G_d(K_n)=\kappa_d(2\log n)^{d/2}
             +O_d((\log n)^{(d-1)/2}),
\]
where $\kappa_d$ denotes the volume of the Euclidean unit ball in $\R^d$.
The proof adapts the method of B\'ar\'any and Vu \cite{BV} to the
lattice point enumerator. For the lower variance bound it suffices to
consider the lattice points on a single sphere. For the matching upper
bound in dimensions $d\geq5$, we estimate the inclusion probabilities
on the neighbouring spheres and count pairs of lattice points at small
distance from one another.
\end{abstract}

\maketitle

\section{Gaussian polytopes and the lattice point enumerator}
\label{sec:introduction}

Fix an integer $d\geq4$. Let $x_1,x_2,\ldots$ be independent random
vectors with the standard Gaussian distribution $\Psi=\Psi_d$ on $\R^d$,
whose Lebesgue density is given by
\[
    \psi(x)=(2\pi)^{-d/2}\exp(-\norm{x}^2/2),
\]
where $\norm{x}$ denotes the Euclidean norm of $x \in \R^d$.
Let $\Phi$ denote the standard one-dimensional Gaussian distribution
function. The \emph{Gaussian polytope} generated by the first $n$ points is
\[
    K_n:=\conv\{x_1,\ldots,x_n\}
    :=\left\{
        \sum_{i=1}^{n}\lambda_i x_i:
        \sum_{i=1}^{n}\lambda_i=1,\quad
        \lambda_i\geq0\ \text{for all }i
      \right\}.
\]
Gaussian polytopes constitute a fundamental model in the theory
of random polytopes. Questions concerning the asymptotic behaviour
of their geometric and combinatorial functionals, and in particular
their fluctuations and limiting distributions, have been studied
extensively, for instance in \cite{BV,BVcor,CY,HR}.

For a bounded Borel set $A\subset\R^d$, its lattice point enumerator is
\[
    G_d(A):=\#(A\cap\Z^d).
\]
We keep the lattice $\Z^d$ fixed
throughout, without any random translation or rotation. We write
$\kappa_d$ for the volume of the Euclidean unit ball $B_d(0,1)$, that is,
\[
    \kappa_d:=\vol_d(B_d(0,1)).
\]

B\'ar\'any and Vu \cite{BV} proved central limit theorems for the
volume and the face numbers of Gaussian polytopes. For the number of
vertices, the first proof is due to Hueter \cite{Hueter99}, as
acknowledged in the correction \cite{BVcor}.

To see how the fixed lattice enters the problem, consider a ball
centred at the origin. As its squared radius reaches a positive integer
$m$, the lattice point enumerator jumps by the number of representations
of $m$ as a sum of $d$ squares, with signs and order taken into account.
An arbitrarily small increase in the radius can thus add many lattice
points at once. For a Gaussian polytope, the boundary cuts across
such spheres, and the sample determines which of their lattice points
belong to the hull. Our main result describes the fluctuations
of the total number of lattice points in $K_n$.

\begin{theorem}\label{thm:main}
For every fixed integer $d\geq4$, there are constants $c_d,C_d\in(0,\infty)$ and an
integer $n_d$ such that, for all $n\geq n_d$,
\begin{equation}\label{eq:main-clt}
 \sup_{t\in\R}\left|
 \P\left(\frac{G_d(K_n)-\E G_d(K_n)}
 {\sqrt{\var G_d(K_n)}}\leq t\right)-\Phi(t)\right|
 \leq C_d(\log n)^{-(d-2)/4}(\log\log n)^d.
\end{equation}
The variance satisfies
\begin{equation}\label{eq:main-variance}
 \begin{aligned}
 c_d(\log n)^{(d-2)/2}
 &\leq\var G_d(K_n)\leq C_d(\log n)^{(d-2)/2}
 &&\quad\text{if }d\geq5,\\
 c_4\log n
 &\leq\var G_4(K_n)\leq C_4(\log n)(\log\log n)^{5/2}
 &&\quad\text{if }d=4.
 \end{aligned}
\end{equation}
Moreover, as $n\to\infty$,
\begin{equation}\label{eq:main-mean}
 \E G_d(K_n)=\kappa_d(2\log n)^{d/2}
             +O_d((\log n)^{(d-1)/2}).
\end{equation}
In particular, the centred lattice point enumerator divided by its
standard deviation converges in distribution to a standard Gaussian.
\end{theorem}

For nonnegative functions $f$ and $g$, we write
$f(n)\asymp_d g(n)$ if
$c_dg(n)\leq f(n)\leq C_dg(n)$ for all sufficiently large $n$,
with positive constants $c_d$ and $C_d$ depending only on $d$.

An important difference between the lattice point enumerator and volume is
already visible at the level of second-order fluctuations. The upper
bound of Hug and Reitzner \cite{HR} and the lower bound of B\'ar\'any
and Vu \cite[Theorem~6.1]{BV} give
\[
    \var \vol_d(K_n)\asymp_d(\log n)^{(d-3)/2},
\]
whereas, by \eqref{eq:main-variance}, for $d\geq5$ we have
\[
    \var G_d(K_n)\asymp_d(\log n)^{(d-2)/2}.
\]
Thus, for $d\geq5$, the standard deviation of the lattice point
enumerator exceeds that of the volume by a factor of order
$(\log n)^{1/4}$. For $d=4$ the same comparison gives a factor
of at least $c_4(\log n)^{1/4}$. In particular, the central limit theorem for
volume alone does not account for the fluctuations of $G_d(K_n)$.

\begin{remark}[The lattice point discrepancy]\label{rem:discrepancy}
Theorem~\ref{thm:main} implies a central limit theorem for the
lattice point discrepancy
\[
 D_n:=G_d(K_n)-\vol_d(K_n).
\]
Indeed, the upper bound for the volume variance in \cite{HR} together
with the lower bound in \eqref{eq:main-variance} gives
\[
 \sqrt{\var\vol_d(K_n)}\leq C_d(\log n)^{-1/4}\sqrt{\var G_d(K_n)}.
\]
Applying the reverse triangle inequality in $L^2$ to the centred
lattice point enumerator and the centred volume, we obtain
\[
 \Bigl|\sqrt{\var D_n}-\sqrt{\var G_d(K_n)}\Bigr|
 \leq\sqrt{\var\vol_d(K_n)},
\]
hence $\var D_n/\var G_d(K_n)\to1$. In particular, the bounds
in \eqref{eq:main-variance} also hold for $\var D_n$, possibly with
different constants. Moreover,
\[
 \frac{D_n-\E D_n}{\sqrt{\var D_n}}
 =\frac{\sqrt{\var G_d(K_n)}}{\sqrt{\var D_n}}\cdot
  \frac{G_d(K_n)-\E G_d(K_n)}{\sqrt{\var G_d(K_n)}}
 -\frac{\vol_d(K_n)-\E\vol_d(K_n)}{\sqrt{\var D_n}}.
\]
The first factor tends to one, and the last term tends to zero in $L^2$.
By Theorem~\ref{thm:main} and Slutsky's lemma,
$(D_n-\E D_n)/\sqrt{\var D_n}$ converges in distribution to a standard
Gaussian.
\end{remark}

The restriction $d\geq4$ in the central limit theorem enters through
two arithmetic estimates, both based on Jacobi's four-square formula.
For the lower variance bound we use a single sphere. Its squared radius
$m_n$ is an odd integer within distance one of $2\log n-\log\log n$.
Oddness ensures that the sphere contains sufficiently many lattice
points. The choice of radius ensures that, in the Poisson model
introduced in Section~\ref{sec:strategy}, each such point belongs to
the hull with probability bounded away from both zero and one.
Positive association then allows us to retain the sum of their
individual variances.

For the normal approximation we count the lattice points in a thin
spherical shell which contains the boundary of $K_n$ with high
probability. Although the radial width of the shell tends to zero,
the squared norms of its lattice points range over an interval of
length $O_d(\log\log n)$. We associate a local indicator with each of
these points and construct a dependency graph for the indicators.
The number of vertices and the maximal degree of this graph account
for the factor $(\log\log n)^d$ in \eqref{eq:main-clt}. In the last
term of Rinott's bound, the count of the entire shell contributes
one factor of $\log\log n$, and the square of the uniform degree
bound contributes $(\log\log n)^{d-1}$.

For the variance, estimating the contribution of every lattice point
in the shell by the same constant already costs a factor of order
$\log\log n$ in our upper bound. To see how to avoid this loss,
consider a point on the sphere of squared radius $j$. For $j<m_n$
we estimate the probability that the point is missed, and for
$j>m_n$ the probability that it is covered. In this way we obtain
the bound $C_d e^{-|j-m_n|/2}$ for the variance of the corresponding
local indicator. If $d\geq5$, each sphere in the shell contains at
most $C_d(\log n)^{(d-2)/2}$ lattice points. Summing over $j$ now
gives an upper bound of the same order as the lower bound obtained
from the critical sphere alone. As for the covariances, we show in
Subsection~\ref{subsec:sharp-variance} that the sum of their absolute
values over distinct pairs is of smaller order. The point here is
to count neighbouring pairs with given squared norms and given
difference.

In dimension four the number of lattice points on a single sphere
can be too large for this argument. In fact, a uniform upper bound
of order $\log n$ is impossible. We show in
Remark~\ref{rem:variance-four} that there is a sequence $n_J\to\infty$
along which
\[
    \var G_4(K_{n_J})\geq c\,(\log n_J)\log\log\log n_J.
\]
Along this sequence the critical sphere alone contains sufficiently
many lattice points to give the additional factor $\log\log\log n_J$.

The leading term in \eqref{eq:main-mean} is the volume of the ball
of radius $\sqrt{2\log n}$. The normalization in \eqref{eq:main-clt}
uses the exact mean and variance of $G_d(K_n)$. Replacing the mean by
the volume of this ball would require
\begin{equation}\label{eq:mean-centering}
    \E G_d(K_n)-\kappa_d(2\log n)^{d/2}
    =o\!\left(\sqrt{\var G_d(K_n)}\right),
\end{equation}
a conclusion which does not follow from \eqref{eq:main-mean}.
Indeed, for $d\geq5$ the standard deviation is of order
$(\log n)^{(d-2)/4}$, whereas the error bound in \eqref{eq:main-mean}
is larger by a factor of order $(\log n)^{d/4}$. For $d=4$ the
corresponding ratio of the two upper bounds is of order
$(\log n)(\log\log n)^{-5/4}$, which also tends to infinity.

\medskip

\noindent\textbf{Notation and conventions.}
Throughout the paper we assume that $n$ is large whenever needed, and all
asymptotic notation is understood as $n\to\infty$ with the dimension $d$
fixed. Given nonnegative functions $f(n)$ and $g(n)$, we write
$f(n)=O(g(n))$ (respectively $f(n)=\Omega(g(n))$) if there is a positive
constant $C$, independent of $n$, such that $f(n)\leq Cg(n)$
(respectively $f(n)\geq Cg(n)$) for all sufficiently large $n$. We write $f(n)\asymp g(n)$ if both relations hold with constants independent of $n$. Also, we write $f(n)=o(g(n))$ if
$f(n)/g(n)$ tends to zero. Positive constants denoted by $c_d$ and $C_d$ depend only on $d$
and may change from one occurrence to another.

We work in $\R^d$ with the Euclidean scalar product
$\langle\cdot,\cdot\rangle$ and Euclidean norm $\norm{\cdot}$, and write
\[
    S^{d-1}=\{u\in\R^d:\norm{u}=1\}
\]
for the unit sphere and $u^\perp$ for the hyperplane orthogonal to
$u\in S^{d-1}$. For $x\in\R^d$ and $t\geq0$, $B_d(x,t)$ denotes the closed
Euclidean ball with centre $x$ and radius $t$, and we write
$B_d(t):=B_d(0,t)$. Since the dimension is fixed, we also write
$B(x,t)=B_d(x,t)$ and $B(t)=B_d(t)$. Lebesgue measure is denoted by $\vol_d$.
We write $\#A$ for the cardinality of a set $A$, and
$\floor{\,\cdot\,}$, $\ceil{\,\cdot\,}$ for the lower and upper integer
parts of a real number. For a measurable set $S\subset\R^d$, its Gaussian
content is
\[
    \Psi(S)=\int_S\psi(x)\,dx.
\]

For a finite set $\mathcal X\subset\R^d$, $\conv\mathcal X$ denotes its
convex hull, with the conventions $\conv\emptyset=\emptyset$ and
$G_d(\emptyset)=0$. The support function of a nonempty compact convex
set $K\subset\R^d$ is
\[
    h_K(u)=\max_{x\in K}\langle x,u\rangle,
    \qquad u\in S^{d-1},
\]
and we use repeatedly that
\[
    B(t)\subset K
    \quad\Longleftrightarrow\quad
    h_K(u)\geq t
    \quad\text{for every }u\in S^{d-1}.
\]

We denote probability, expectation, variance and covariance by
$\P$, $\E$, $\var$ and $\cov$, respectively, and write $\ind_E$ for the
indicator of an event or a set. For $p\geq1$,
\[
    \norm{Y}_p=(\E|Y|^p)^{1/p}.
\]
We write $\delta_x$ for the Dirac counting measure at $x\in\R^d$, and
identify a point process with almost surely finitely many points with the
corresponding finite point configuration whenever it appears inside a
convex hull or a lattice count.

The truncated law $\Psi'$, the auxiliary models $K'_{n,k}$, $K'_n$ and
$\Pi_n$, and the parameters $c_0$, $C_0$, $r$, $R$ and $\ell$ are
introduced in Section~\ref{sec:strategy}.

\section{Background and related work}
\label{sec:related-work}

The modern theory of random polytopes goes back to the work of R\'enyi and
Sulanke \cite{RS63} in the 1960s. We refer to the survey
\cite{BaranySurvey} for a historical account and further references.
Much of the early work concerned expectations
of geometric and combinatorial functionals, while later developments brought
variance estimates, concentration and limit theorems. For
related fluctuation results for random polytopes generated in convex bodies,
see, among others, Reitzner \cite{Reitzner} and B\'ar\'any and Reitzner
\cite{BR}.

Gaussian polytopes form one of the basic models in this theory.
Since the sampling distribution has unbounded support, the Gaussian
polytope expands with the sample size. Hug and Reitzner \cite{HR}
obtained variance estimates and laws of large numbers for intrinsic volumes
and face numbers. The proof of the central limit theorems of
B\'ar\'any and Vu \cite{BV}
combines truncation of the Gaussian distribution, Poissonization, geometric
confinement, a decomposition into weakly dependent local contributions and a
normal approximation theorem for dependency graphs. Calka and Yukich
\cite{CY} later obtained variance asymptotics and scaling limits for Gaussian
polytopes by studying the local geometry of their boundary.

Our aim is to obtain an analogue of the volume central limit theorem
in \cite{BV} for the lattice point enumerator. The latter belongs to a
classical line of research in discrete and convex geometry.
For a bounded set $K\subset\R^d$,
\[
    G_d(K)=\#(K\cap\Z^d)
\]
may be viewed as a discrete counterpart of Lebesgue measure. For instance, if
$K$ is a convex body, then
\[
    \frac{G_d(tK)}{t^d}\longrightarrow\vol_d(K),
    \qquad t\to\infty.
\]
This connection has led to discrete
analogues of several classical inequalities from convex geometry. Iglesias,
Yepes Nicol\'as and Zvavitch \cite{IYZ} established geometric and functional
Brunn--Minkowski type inequalities for the lattice point enumerator.
Alonso-Guti\'errez, Lucas and Yepes Nicol\'as \cite{ALY} obtained lattice
analogues of Rogers--Shephard and Berwald type inequalities, while discrete
$L_p$ Brunn--Minkowski inequalities were developed in \cite{HLY}. More
recently, Alonso-Guti\'errez, Lucas Mar\'in and Mart\'in Go\~ni \cite{AGLMG}
obtained discrete counterparts of inequalities related to Zhang's projection
inequality. In these results the corresponding continuous inequalities can
be recovered by dilation, or equivalently by refining the underlying lattice.

The connection with volume also suggests considering limit theorems
for valuations of random polytopes. For instance, Grygierek
\cite[Theorem~1]{Gry} proves a normal approximation theorem for a
class of continuous, motion invariant valuations in the setting of
Poisson sampling in a smooth convex body. The lattice point enumerator
is a valuation, but it has neither of these two properties. A translation
of a small ball can change its count from one to zero. Moreover, the
balls $B(1-1/k)$, $k\geq2$, converge to $B(1)$ in the Hausdorff
metric, yet their lattice counts are all equal to one, while
$G_d(B(1))=2d+1$.

The variance of the lattice point enumerator has also been
studied in other random models. Jan\'a\v{c}ek \cite{Janacek}
studied second moments and variance asymptotics for lattice
point counts in randomly translated and rotated dilates
of bounded sets. Colzani, Gariboldi and Gigante \cite{CGG}
obtained variance asymptotics for lattice point counts in
randomly translated thin annuli. In these works, randomness
comes from the position of a deterministic set. Here the
lattice is fixed and the random set is the Gaussian polytope.

Our proof follows the method of B\'ar\'any and Vu
\cite{BV}, but requires additional estimates for the number
of lattice points close to the boundary of the polytope.
The volume of a thin spherical shell alone does not control
the number of lattice points it contains. We therefore need
upper bounds for the number of lattice points in such shells,
as well as lower bounds for the number of lattice points
on suitably chosen spheres. The upper variance bound for $d\geq5$
also requires an estimate for the number of pairs of nearby lattice
points in the shell. We introduce the auxiliary models and outline
the proof in Section~\ref{sec:strategy}.

\section{Auxiliary models and proof strategy}
\label{sec:strategy}

To prove the central limit theorem for $G_d(K_n)$, we compare it with
the lattice point enumerators of two auxiliary polytopes, the truncated
polytope $K'_n$ and the Poisson polytope $\Pi_n$, defined below.
Independence of the Poisson processes in disjoint regions will
allow us to prove a normal approximation for a sum of local
indicators. The comparisons then transfer this approximation
to $G_d(K'_n)$ and $G_d(K_n)$.

In the notation of B\'ar\'any and Vu \cite{BV}, we choose
\begin{equation}\label{eq:parameters}
 c_0=5d+18,\qquad C_0=\frac{c_0-d+2}{2}=2d+10,
\end{equation}
and define the inner radius $r$, the truncation radius $R$ and the local
observation radius $\ell$ by
\begin{equation}\label{eq:radii}
 r^2=2\log n-4\log\log n,
 \qquad R^2=2\log n+c_0\log\log n,
 \qquad \ell=2\sqrt{R^2-r^2}.
\end{equation}
In particular,
\begin{equation}\label{eq:width}
 \begin{aligned}
 R^2-r^2&=(c_0+4)\log\log n,\qquad
          \ell=O_d(\sqrt{\log\log n}),\\
 R-r&=O_d(\log\log n/\sqrt{\log n})=o(1).
 \end{aligned}
\end{equation}
The three radii above serve different purposes. The outer radius $R$
truncates the Gaussian sample with a sufficiently small error.
The inner radius $r$ specifies a ball contained in the polytope
with high probability. On the event
$B(r)\subset\Pi_n\subset B(R)$, the localization lemma in
Section~\ref{sec:graph} allows us to determine whether a lattice
point $z$ belongs to $\Pi_n$ using only $B(r)$ and the Poisson
points in $B(z,\ell)$. The constants are
chosen so that the truncation and confinement errors remain negligible
in the comparisons of means, variances and distribution functions
carried out later.

As in \cite{BV}, we suppress the dependence of $r$ and $R$ on $n$.
We do the same for $\ell$ and for the truncated law $\Psi'$ below.

\medskip

Let $\Psi'$ be the Gaussian probability measure conditioned on $B(R)$,
given for every Borel set $A\subset\R^d$ by
\begin{equation}\label{eq:truncated-density}
 \Psi'(A)=\frac{\Psi(A\cap B(R))}{\Psi(B(R))}.
\end{equation}
For each $n$, let $x'_{n,1},x'_{n,2},\ldots$ be independent with this
distribution, and set
\[
 K'_{n,k}=\conv\{x'_{n,1},\ldots,x'_{n,k}\},\qquad K'_n=K'_{n,n}.
\]
The first subscript records the dependence of the sampling law on $n$.
When $k$ changes, the truncation radius and the law $\Psi'$ remain fixed.

On the same probability space, take a Poisson random variable $n'$ of
mean $n$, independent of the entire sequence $(x'_{n,j})_{j\geq1}$.
Define the random counting measure and its hull by
\begin{equation}\label{eq:poisson-representation}
 X(n):=\sum_{j=1}^{n'}\delta_{x'_{n,j}},\qquad
 \Pi_n:=\conv X(n)=K'_{n,n'}.
\end{equation}
Here $X(n)(A)$ denotes the number of process points in a Borel set $A$.
Inside a convex hull we identify the process with its finite point
configuration. The notation $\Psi,\Psi',X(n),n',K_n,K'_n,\Pi_n$ follows
\cite{BV}. This construction realizes the Poisson process itself,
together with the binomial polytope $K'_n$, on one space.

By \cite[Proposition~3.5]{LastPenrose}, applied with mixing distribution
$\operatorname{Po}(n)$ and sampling law $\Psi'$, the counting measure
$X(n)$ is a Poisson point process with intensity measure $n\Psi'$.
Moreover, for pairwise disjoint Borel regions $C_1,\ldots,C_q$, its
restrictions to these regions are independent Poisson processes by
\cite[Theorem~5.2]{LastPenrose}. We use this independence of the full
restricted processes in the dependency graph argument, and the original
Poisson law in the association argument.

The comparison of $K_n$ with $K'_n$ uses a different coupling,
constructed in Section~\ref{sec:first-coupling}.
Both $K'_n$ and $\Pi_n$ lie in $B(R)$ deterministically. We use
\begin{equation}\label{eq:rate}
 \varepsilon(n)=(\log n)^{-(d-2)/4}(\log\log n)^d
\end{equation}
for the target upper bound on the normal approximation error.

\subsection{Outline of the proof}
We describe the main steps in the proof of Theorem~\ref{thm:main}.
Section~\ref{sec:background} records the comparison, normal approximation
and association results that we shall use.
\begin{enumerate}
\item[Step 1.]
\emph{Common estimates, confinement and expectation.}
Section~\ref{sec:preparations} establishes Gaussian tails, lattice counts
in balls, measurability and moment bounds. Section~\ref{sec:sandwich}
then proves that the random hull
contains $B(r)$ with high probability and derives the expectation estimate
for all three models. The inner containment is also used in the
second coupling and in the local decomposition.

\item[Step 2.]
\emph{A variance lower bound in the Poisson model.}
In Section~\ref{sec:variance}, we choose a sphere containing
many lattice points such that, for each of these points,
the probability of belonging to $\Pi_n$ is bounded away
from both zero and one. Each corresponding indicator
therefore has variance bounded below by a positive constant.
Positive association gives non-negative covariances, so
these individual variances provide a lower bound for
$\var G_d(\Pi_n)$. The resulting variance lower bound is then transferred to
the two binomial models and to the localized sum used in the
normal approximation.

\item[Step 3.]
\emph{The first coupling.} Section~\ref{sec:first-coupling} compares
$K_n$ with $K'_n$ by resampling only Gaussian points outside $B(R)$.
The probability that some point is resampled is a sufficiently small negative
power of $\log n$, and the moment bounds control the resulting errors
in the means and variances.

\item[Step 4.]
\emph{The second coupling.} Section~\ref{sec:second-coupling} compares
$K'_n$ with $\Pi_n$. With high probability, the Poisson sample size
$n'$ lies close to $n$ and the convex hulls agree for all sample sizes
between $n'$ and $n$. The two couplings transfer
the variance lower bound and reduce normal approximation for the
binomial models to normal approximation for the Poisson model.

\item[Step 5.]
\emph{Local indicators and their graph.} For each lattice point $z\in B(R)\setminus B(r)$,
Section~\ref{sec:graph} replaces the indicator of
$z\in\Pi_n$ by the indicator of
\[
    z\in\conv\bigl(B(r)\cup(X(n)\cap B(z,\ell))\bigr).
\]
Together with the deterministic count in $B(r)$, these indicators
define a localized sum on every configuration, which agrees
with $G_d(\Pi_n)$ on the confinement event
$B=\{B(r)\subset\Pi_n\subset B(R)\}$. We verify the dependency
property and then bound the number of vertices and the maximal degree.

\item[Step 6.]
\emph{Normal approximation and upper variance bounds.}
Section~\ref{sec:localized-clt} transfers the Poisson variance lower
bound to the localized sum and applies Rinott's theorem. The bounds
on the number of vertices and the maximal degree also give an upper
variance bound in all dimensions $d\geq4$. For $d\geq5$ we obtain the
matching upper bound by estimating the individual variances and
counting the edges of the graph.

\item[Step 7.]
\emph{Return to the original model.}
Subsection~\ref{sec:remove-localization} transfers the CLT from the
localized sum to the Poisson polytope.
Subsection~\ref{subsec:completion-proof} then uses the two couplings
to pass first to $K'_n$ and finally to $K_n$, completing the proof
of Theorem~\ref{thm:main}.
\end{enumerate}

The order of the last steps is important. We use independence of the
restrictions to disjoint regions under the original Poisson law.
The confinement event $B$ enters only when we compare the local sum
with the lattice point enumerator. Conditioning the process on $B$
could introduce dependence between the restrictions.

\section{Comparison and probabilistic tools}
\label{sec:background}

We record the tools that turn geometric and arithmetic estimates into a
central limit theorem. We first give a comparison lemma for random variables that
agree with high probability. We then recall Rinott's normal
approximation theorem and positive association for Poisson
processes.

\subsection{Comparison on an event of equality}

For a real random variable $Y\in L^2$ with $\var Y>0$, abbreviate its
normal approximation error by
\[
 \normalerror(Y):=\sup_{t\in\R}
 \left|\P\left(\frac{Y-\E Y}{\sqrt{\var Y}}\leq t\right)-\Phi(t)\right|.
\]

We shall use the following lemma for three comparisons. The first coupling
compares $G_d(K_n)$ with $G_d(K'_n)$, and the second compares
$G_d(K'_n)$ with $G_d(\Pi_n)$. Finally, we compare $G_d(\Pi_n)$ with
the localized sum of Section~\ref{sec:graph}. In each case the two
random variables are defined on the same probability space and agree
outside an event of small probability. Equality with high probability
controls their distribution functions at a common threshold. To compare
the standardized variables we also need to control the changes in the
mean and the standard deviation.

The estimates
\eqref{eq:comparison-mean}--\eqref{eq:comparison-bounded} are elementary,
and \eqref{eq:comparison-standardized} is essentially
\cite[Lemma~4.1]{BV}. We include the proofs for completeness, since we use
these estimates with explicit constants.

\begin{lemma}[Comparison on an event of equality]
\label{lem:comparison}
Let $Y,Y'$ be real random variables on the same probability space, and
suppose that $Y=Y'$ on an event $E$. Put $p=\P(E^c)$. Then
\begin{align}
  |\E Y-\E Y'|
 &\leq (\norm{Y}_2+\norm{Y'}_2)p^{1/2}, \;\; \text{if } Y,Y'\in L^2,
 \label{eq:comparison-mean}\\
   |\var Y-\var Y'|
 &\leq 2(\norm{Y}_4+\norm{Y'}_4)^2p^{1/2}, \;\; \text{if } Y,Y'\in L^4,
 \label{eq:comparison-variance}\\
 \sup_{s\in\R}|\P(Y\leq s)-\P(Y'\leq s)|
 &\leq p.\label{eq:comparison-cdf}
\end{align}
If, in addition, $0\leq Y,Y'\leq T$ almost surely, then
\begin{equation}\label{eq:comparison-bounded}
 |\E Y-\E Y'|\leq Tp,
 \qquad |\var Y-\var Y'|\leq3T^2p.
\end{equation}
If $Y,Y'\in L^2$ and both variances are positive, write
$\mu=\E Y$, $\mu'=\E Y'$, $\sigma^2=\var Y$ and
${\sigma'}^2=\var Y'$. Whenever $|\sigma/\sigma'-1|\leq1/2$,
\begin{equation}\label{eq:comparison-standardized}
 \normalerror(Y)\leq\normalerror(Y')+p
 +C\frac{|\mu-\mu'|}{\sigma'}
 +C\left|\frac{\sigma}{\sigma'}-1\right|,
\end{equation}
where one may take $C=2e^{-1/2}/\sqrt{2\pi}$.
\end{lemma}

\begin{proof}
The same observation gives both moment estimates. If $U,U'\in L^2$
agree on $E$, then Cauchy--Schwarz yields
\[
 |\E U-\E U'|
 =\bigl|\E[(U-U')\ind_{E^c}]\bigr|
 \leq\bigl(\norm{U}_2+\norm{U'}_2\bigr)p^{1/2}.
\]
Taking $U=Y$ and $U'=Y'$ proves \eqref{eq:comparison-mean}.
If $Y,Y'\in L^4$, we can also apply this estimate to $Y^2$ and
$(Y')^2$. Writing $\mu=\E Y$ and $\mu'=\E Y'$, we obtain
\begin{align*}
 |\var Y-\var Y'|
 &\leq |\E Y^2-\E {Y'}^2|+|\mu-\mu'|\,|\mu+\mu'|\\
 &\leq \bigl(\norm{Y}_4^2+\norm{Y'}_4^2\bigr)p^{1/2}
       +\bigl(\norm{Y}_2+\norm{Y'}_2\bigr)^2p^{1/2}\\
 &\leq 2\bigl(\norm{Y}_4+\norm{Y'}_4\bigr)^2p^{1/2},
\end{align*}
where we used the monotonicity of the $L^p$ norms on a probability
space. This proves \eqref{eq:comparison-variance}.

For each $s\in\R$ the indicators of $\{Y\leq s\}$ and $\{Y'\leq s\}$
can differ only on $E^c$. The difference of their expectations is
therefore bounded in absolute value by $p$, proving
\eqref{eq:comparison-cdf} without any moment assumption.

When $0\leq Y,Y'\leq T$, we can retain the full factor $p$ in both
moment estimates. Indeed,
\[
 |Y-Y'|\leq T\ind_{E^c},\qquad
 |Y^2-{Y'}^2|\leq T^2\ind_{E^c}.
\]
Hence $|\mu-\mu'|\leq Tp$ and, since $|\mu+\mu'|\leq2T$,
\[
 |\var Y-\var Y'|\leq T^2p+2T\cdot Tp=3T^2p.
\]
This gives \eqref{eq:comparison-bounded}.

It remains to compare the standardized laws. Suppose that both
variances are positive and put
\[
 a=\frac{\mu-\mu'}{\sigma'},\qquad b=\frac{\sigma}{\sigma'}.
\]
For a fixed $t\in\R$, we compare the two distribution functions at
the same threshold $\mu+\sigma t$. In the standardization of $Y'$,
this threshold corresponds to
\[
 \frac{\mu+\sigma t-\mu'}{\sigma'}=a+bt.
\]
Consequently, \eqref{eq:comparison-cdf} and the definition of
$\normalerror(Y')$ give
\begin{align*}
 \left|\P\left(\frac{Y-\mu}{\sigma}\leq t\right)-\Phi(t)\right|
 &\leq p+
 \left|\P\left(\frac{Y'-\mu'}{\sigma'}\leq a+bt\right)-\Phi(a+bt)\right|\\
 &\qquad+|\Phi(a+bt)-\Phi(t)|\\
 &\leq p+\normalerror(Y')+|\Phi(a+bt)-\Phi(t)|.
\end{align*}

To bound the last term uniformly in $t$, let $\phi=\Phi'$ and separate
the change of location from the change of scale. The former contributes
at most $\phi(0)|a|$. For the latter, observe that every $c$ between
$1$ and $b$ belongs to $[1/2,3/2]$ by assumption. Thus
\[
 \left|\frac{d}{dc}\Phi(ct)\right|
 =|t|\phi(ct)
 \leq 2\sup_{u\in\R}|u|\phi(u)=2\phi(1),
\]
since $u\mapsto u e^{-u^2/2}$ attains its maximum on $[0,\infty)$
at $u=1$. The mean value theorem now gives
\begin{align*}
 |\Phi(a+bt)-\Phi(t)|
 &\leq |\Phi(a+bt)-\Phi(bt)|+|\Phi(bt)-\Phi(t)|\\
 &\leq\phi(0)|a|+2\phi(1)|b-1|.
\end{align*}
Since $\phi(0)\leq2\phi(1)=2e^{-1/2}/\sqrt{2\pi}$, taking the
supremum over $t$ proves \eqref{eq:comparison-standardized}.
\end{proof}

We will repeatedly use the elementary implication
\begin{equation}\label{eq:variance-to-sd}
 \left|\frac{\sigma}{\sigma'}-1\right|
 =\frac{|\sigma^2-\sigma'^2|}{\sigma'(\sigma+\sigma')}
 \leq\frac{|\sigma^2-\sigma'^2|}{\sigma'^2}.
\end{equation}
Thus relative variance estimates tending to zero both justify the
hypothesis on $\sigma/\sigma'$ and control its contribution to
\eqref{eq:comparison-standardized}.

\subsection{Dependency graphs and normal approximation}

Our Poisson lattice count will later be replaced by a sum of local
indicators. Rinott's theorem turns this locality into a
normal approximation through a dependency graph. We record the precise
form needed below.

\begin{definition}
A graph on an index set $V$ is a \emph{dependency graph} for a family
$(\xi_v)_{v\in V}$ if, whenever $V_1,V_2\subset V$ are disjoint and no
edge joins $V_1$ to $V_2$, the random vectors $(\xi_v)_{v\in V_1}$ and
$(\xi_v)_{v\in V_2}$ are independent.
\end{definition}

\begin{theorem}[Rinott {\cite[Theorem 2.2, p.~137]{Rinott}}]
\label{thm:rinott}
Let $\xi_1,\ldots,\xi_m$ have a dependency graph with maximal degree
strictly smaller than a positive integer $D$. Suppose that
$|\xi_i-\E\xi_i|\leq M$ almost surely for every $i$, and put
$\sigma^2=\var(\sum_{i=1}^m\xi_i)>0$, with $\sigma>0$. Then
\begin{equation}\label{eq:rinott}
 \normalerror\left(\sum_{i=1}^m\xi_i\right)
 \leq\frac{DM}{\sigma}
 \left(\frac1{\sqrt{2\pi}}
 +16\frac{\sqrt{mD}\,M}{\sigma}
 +10\frac{mDM^2}{\sigma^2}\right).
\end{equation}
\end{theorem}

In the notation of \cite[Theorem~2.2]{Rinott}, we take $n=m$ and
$B=M$ and factor out $DM/\sigma$. In particular, we may take $D$ to be
one plus the maximal degree. After expansion, the last term in
\eqref{eq:rinott} is $10mD^2M^3/\sigma^3$.

In our application the summands are indicators, so we may take $M=1$.
After verifying the dependency property, we therefore need upper bounds
for the number $m$ of summands and the degree parameter $D$, together
with a lower bound for $\sigma^2$.
These estimates are established in Sections~\ref{sec:graph}
and~\ref{sec:localized-clt}.

\subsection{Positive association}

We also use positive association of Poisson processes. A functional $F$
of a point configuration is called increasing if
$F(\chi+\delta_x)\geq F(\chi)$ for every configuration $\chi$ and
every point $x$, where $\delta_x$ is the Dirac counting measure at $x$.

\begin{lemma}[Harris--FKG {\cite[Theorem 20.4]{LastPenrose}}]
\label{lem:association}
Let $\eta$ be a Poisson point process on $\R^d$ with finite Borel
intensity measure. If $F,H$ are measurable increasing functionals with
$F,H\in L^2(\P_\eta)$, then
$\cov(F(\eta),H(\eta))\geq0$.
\end{lemma}

The lemma applies to each
indicator that a given point belongs to the
convex hull. We apply the lemma under the original Poisson law, without
conditioning on any geometric event.

\section{Geometric and probabilistic preparations}
\label{sec:preparations}

We record the estimates on Gaussian tails, lattice counts
and moments used below. We also verify that the lattice
counts and the relevant geometric events are measurable.

\subsection{Gaussian tails}

Radial tails will control the truncation error, while
one-dimensional tails enter the confinement and inclusion
estimates. We record the following standard bounds in the form
given in \cite[equations~(7)--(8), p.~1596]{BV}.

\begin{lemma}[Gaussian tails]\label{lem:gaussian-tails}
There are constants $c_d,C_d>0$ such that, for $t\geq1$ and
$u\in S^{d-1}$,
\begin{align}
 c_dt^{d-2}e^{-t^2/2}
 &\leq\P(\norm{x_1}>t)\leq C_dt^{d-2}e^{-t^2/2},
 \label{eq:radial-tail}\\
 c_dt^{-1}e^{-t^2/2}
 &\leq\P(\langle x_1,u\rangle>t)
 \leq C_dt^{-1}e^{-t^2/2}.
 \label{eq:projection-tail}
\end{align}
\end{lemma}

For all sufficiently large $n$, the choice of $R$ consequently gives
\begin{equation}\label{eq:outer-tail}
 1-\Psi(B(R))\leq C_dn^{-1}(\log n)^{(d-2-c_0)/2}
 =C_dn^{-1}(\log n)^{-C_0}.
\end{equation}
Indeed, applying the radial upper bound at the truncation radius, since
\[
 R^2=2\log n+c_0\log\log n
 \qquad\text{and}\qquad
 \frac{R^2}{\log n}\longrightarrow2,
\]
we have that
\[
 R^{d-2}=O_d((\log n)^{(d-2)/2}),
 \qquad
 e^{-R^2/2}=n^{-1}(\log n)^{-c_0/2}.
\]
Substituting these expressions into \eqref{eq:radial-tail} gives the estimate, where $C_0=(c_0-d+2)/2$ by \eqref{eq:parameters}. Notice also that the right-hand side tends to zero, so
$\Psi(B(R))\geq1/2$ for all sufficiently large $n$.

\subsection{Lattice points in a ball}

Spherical confinement will reduce the expectation estimate to
lattice counts in the balls $B(r)$ and $B(R)$. We also need a bound
valid for every radius to control the lattice count through the
maximum sample norm. The asymptotic estimate below is a standard
consequence of Davenport's counting principle \cite{Davenport}.
We include the elementary cube argument.

\begin{lemma}[Counting points in a ball]\label{lem:ball-count}
As $t\to\infty$,
\begin{equation}\label{eq:ball-asymptotic}
 G_d(B(t))=\kappa_dt^d+O_d(t^{d-1}).
\end{equation}
For every $t\geq0$, $G_d(B(t))\leq(2t+1)^d$.
\end{lemma}

\begin{proof}
We use the standard comparison with unit lattice cubes.
Let
\[
 Q=[-1/2,1/2)^d,
 \qquad
 a=\frac{\sqrt d}{2}.
\]
The half-open cubes $z+Q$, $z\in\Z^d$, form a disjoint partition
of $\R^d$. Each cube has volume one, and every point in $z+Q$
is at distance at most $a$ from its centre $z$.

For $t>a$, define
\[
 U_t=\bigcup_{z\in\Z^d\cap B(t)}(z+Q).
\]
If $x\in B(t-a)$, let $z+Q$ be its unique cube. Then
\[
 \norm{z}\leq\norm{x}+\norm{x-z}\leq(t-a)+a=t,
\]
so $x\in U_t$. Conversely, if $x\in U_t$, its cube has centre
$z\in B(t)$, and
\[
 \norm{x}\leq\norm{z}+\norm{x-z}\leq t+a.
\]
Thus
\[
 B(t-a)\subset U_t\subset B(t+a).
\]

Because the cubes are disjoint and have volume one,
$\vol_d(U_t)=G_d(B(t))$. Taking volumes in the inclusions yields
\[
 \kappa_d(t-a)^d
 \leq G_d(B(t))
 \leq \kappa_d(t+a)^d.
\]
The mean value theorem gives
\[
 |(t\pm a)^d-t^d|
 \leq da(t+a)^{d-1}
 =O_d(t^{d-1}).
\]
Subtracting $\kappa_dt^d$ from the preceding two-sided bound
proves \eqref{eq:ball-asymptotic}.

Finally, for every $t\geq0$, each coordinate of a lattice point
in $B(t)$ is an integer between $-\floor{t}$ and $\floor{t}$.
There are $2\floor{t}+1$ possibilities per coordinate, so
\[
 G_d(B(t))
 \leq(2\floor{t}+1)^d
 \leq(2t+1)^d.
\]
\end{proof}

\subsection{Measurability}
\label{subsec:measurability}

Two arguments below need more than the fact that
$\ind_{\{z\in\Pi_n\}}$ is a random variable. Positive association
(Lemma~\ref{lem:association}) applies to measurable increasing functions
on the space of counting measures, and the dependency graph argument in
Section~\ref{sec:graph} needs each local indicator to be measurable with
respect to the restriction of the process to a ball. Both follow from a
description of the event $\{z\in\conv\chi\}$ by countably many half-space
conditions.

Choose a deterministic sequence $(u_j)_{j\geq1}$ dense
in $S^{d-1}$ and, for $z\in\R^d$, put
\[
 H_j(z)=\{x\in\R^d:\langle x,u_j\rangle\geq\langle z,u_j\rangle\}.
\]
For every finite counting measure $\chi$,
\[
 z\in\conv\chi
 \quad\Longleftrightarrow\quad
 \chi(H_j(z))\geq1\quad\text{for every }j\geq1,
\]
where $\conv\chi$ denotes $\conv(\operatorname{supp}\chi)$, that is,
the convex hull of the points counted by $\chi$. Indeed, if $z$
belongs to the hull, its projection in any direction
cannot exceed the largest projection of the generating points.
Conversely, if $\operatorname{supp} \chi$ is nonempty and $z\notin\conv\chi$, strict
separation gives a direction in which every point of $\chi$ has
projection strictly smaller than that of $z$. These finitely many
strict inequalities persist in a neighbourhood of that direction.
By density, some $u_j$ then satisfies $\chi(H_j(z))=0$.
For the empty configuration, both sides are false.

The right-hand side defines an indicator $F_z$ on the space of
counting measures. For the $\sigma$-field generated by point counts
\cite[Section~2.1]{LastPenrose}, each condition $\chi(H_j(z))\geq1$
is measurable because $H_j(z)$ is a deterministic Borel set. Taking a
countable intersection shows that $F_z$ is measurable.
It is also increasing, since adding a point cannot decrease
any count.
For finite configurations, $F_z(\chi)=\ind_{\{z\in\conv\chi\}}$.
In particular, $I_z=F_z(X(n))$ is the measurable increasing
indicator used in Proposition~\ref{prop:poisson-variance}.

For a sample of $k$ random points $y_1,\ldots,y_k$, the counting
measure $N_k=\sum_{i=1}^k\delta_{y_i}$ is measurable because
$N_k(A)=\sum_{i=1}^k\ind_{\{y_i\in A\}}$ is measurable for every
Borel set $A$. Hence
\[
 G_d(\conv N_k)=\sum_{z\in\Z^d}F_z(N_k)
\]
is measurable as a countable sum of nonnegative measurable functions.
The sum is finite because the hull is bounded, and it vanishes for
$k=0$. This proves the measurability of $G_d(K_n)$ and of every
$G_d(K'_{n,k})$. For the Poisson polytope,
$G_d(\Pi_n)=\sum_{z\in\Z^d}F_z(X(n))$ is measurable for the same reason,
since $X(n)$ is a point process.

\begin{remark}[Measurability of geometric events]
\label{rem:geometric-events}
For each fixed $u\in S^{d-1}$, the support function
$h_K(u)=\max_i\langle y_i,u\rangle$ of a hull generated by a fixed
positive number of random points is measurable, being continuous
in those points. Random sample sizes are handled by partitioning
according to their values, with $h_{\emptyset}(u)=-\infty$.
For any two such hulls $K,L$ on the same probability space and any
deterministic $t\geq0$,
\begin{align*}
 \{K=L\}
 &=\bigcap_{j\geq1}\{h_K(u_j)=h_L(u_j)\},\\
 \{B(t)\subset K\}
 &=\bigcap_{j\geq1}\{h_K(u_j)\geq t\},\\
 \{K\subset B(t)\}
 &=\bigcap_{j\geq1}\{h_K(u_j)\leq t\}.
\end{align*}
These identities follow from continuity of support functions in
the direction and separation of compact convex sets. They also hold
for empty hulls under the stated convention. Thus the confinement
and hull-equality events used below are measurable.
\end{remark}

\subsection{Moment bounds}

The expectation estimate and the first coupling require control
of the untruncated lattice count on the event
$\{K_n\not\subset B(R)\}$.
Writing $M_n=\max_{1\leq j\leq n}\norm{x_j}$, the bound
$G_d(K_n)\leq(2M_n+1)^d$ reduces this task to moment estimates
for $M_n$. We obtain these by integrating the Gaussian tail. The
case $q=2d$ suffices for the expectation, and $q=4d$ gives the
fourth-moment bound needed for the variance comparison. For the
truncated models, containment
in $B(R)$ gives a deterministic bound.

\begin{lemma}[Moment bounds]\label{lem:moments}
For every fixed $q>0$, with $M_n=\max_{1\leq j\leq n}\norm{x_j}$,
\begin{equation}\label{eq:maximum-moments}
 \E M_n^q=O_{d,q}((\log n)^{q/2}).
\end{equation}
In particular,
\begin{equation}\label{eq:fourth-moments}
 \norm{G_d(K_n)}_4+\norm{G_d(K'_n)}_4+
 \norm{G_d(\Pi_n)}_4=O_d((\log n)^{d/2}).
\end{equation}
Also, if $T=G_d(B(R))$, then
\begin{equation}\label{eq:truncated-bound}
 0\leq G_d(K'_{n,k}),G_d(\Pi_n)\leq T=O_d((\log n)^{d/2})
\end{equation}
for every integer $k\geq0$.
\end{lemma}

\begin{proof}
Fix $q>0$. For every nonnegative random variable $W$, Tonelli's
theorem gives
\[
 \E W^q
 =\E\int_0^\infty qt^{q-1}\ind_{\{W>t\}}\,dt
 =\int_0^\infty qt^{q-1}\P(W>t)\,dt.
\]
For $t\geq1$, the union bound and \eqref{eq:radial-tail} imply
\[
 \P(M_n>t)
 \leq\sum_{j=1}^n\P(\norm{x_j}>t)
 \leq C_dnt^{d-2}e^{-t^2/2}.
\]
Set
\[
 A_n=2\sqrt{\log n}.
\]
This choice gives $e^{-A_n^2/2}=n^{-2}$, which compensates for the
factor $n$ in the union bound. For all sufficiently large $n$,
$A_n\geq1$. Splitting the tail integral at $A_n$ and using the
trivial bound $\P(M_n>t)\leq1$ below that point yields
\begin{align*}
 \E M_n^q
 &\leq \int_0^{A_n}qt^{q-1}\,dt
      +C_{d,q}n\int_{A_n}^\infty
                   t^{q+d-3}e^{-t^2/2}\,dt\\
 &=A_n^q+
   C_{d,q}n\int_{A_n}^\infty t^{q+d-3}e^{-t^2/2}\,dt.
\end{align*}

We estimate the remaining integral explicitly. Set $s=q+d-3$.
The assumptions $d\geq4$ and $q>0$ ensure that $s>1$.
For $A>0$, write
\[
 J_s(A)=\int_A^\infty t^s e^{-t^2/2}\,dt.
\]
Integration by parts gives
\[
 J_s(A)
 =A^{s-1}e^{-A^2/2}
 +(s-1)\int_A^\infty t^{s-2}e^{-t^2/2}\,dt.
\]
Since $t^{-2}\leq A^{-2}$ on the integration interval,
\[
 \left(1-\frac{s-1}{A^2}\right)J_s(A)
 \leq A^{s-1}e^{-A^2/2}.
\]
For $A^2\geq2(s-1)$, the coefficient on the left is at least $1/2$,
and consequently
\[
 J_s(A)\leq2A^{s-1}e^{-A^2/2}.
\]
Here $s$ is fixed, so this estimate applies to $A=A_n$ for all
sufficiently large $n$.

Returning to the moment bound, we obtain
\begin{align*}
 \E M_n^q
 &\leq A_n^q+
       C_{d,q}nA_n^{q+d-4}e^{-A_n^2/2}\\
 &\leq 2^q(\log n)^{q/2}
       +C_{d,q}n^{-1}(\log n)^{(q+d-4)/2}.
\end{align*}
The second term is negligible compared with $(\log n)^{q/2}$,
because
\[
 \frac{n^{-1}(\log n)^{(q+d-4)/2}}
      {(\log n)^{q/2}}
 =n^{-1}(\log n)^{(d-4)/2}
 \longrightarrow0.
\]
This proves \eqref{eq:maximum-moments}.

To pass from the maximum norm to the lattice count, observe that
$K_n\subset B(M_n)$. Lemma~\ref{lem:ball-count} therefore gives
\[
 G_d(K_n)\leq(2M_n+1)^d.
\]
Raising to the fourth power and using an elementary bound for the
power of a sum, we get
\[
 G_d(K_n)^4
 \leq(2M_n+1)^{4d}
 \leq C_d(1+M_n^{4d}).
\]
Taking expectations and applying \eqref{eq:maximum-moments}
with $q=4d$ gives
\[
 \E G_d(K_n)^4
 \leq C_d(1+\E M_n^{4d})
 =O_d((\log n)^{2d}).
\]
Taking fourth roots yields
\[
 \norm{G_d(K_n)}_4=O_d((\log n)^{d/2}).
\]

For the truncated models, every sampled point belongs to $B(R)$.
Since the ball is convex, the hull is contained in $B(R)$
regardless of the sample size. Hence, with $T=G_d(B(R))$,
\[
 0\leq G_d(K'_{n,k}),G_d(\Pi_n)\leq T
\]
for every $k\geq0$, including the empty configuration.
Moreover, Lemma~\ref{lem:ball-count} and
$R=O_d(\sqrt{\log n})$ give
\[
 T\leq(2R+1)^d=O_d((\log n)^{d/2}).
\]
This proves \eqref{eq:truncated-bound}. The deterministic bound also
implies
\[
 \norm{G_d(K'_n)}_4\leq T,
 \qquad
 \norm{G_d(\Pi_n)}_4\leq T.
\]
Together with the estimate for $K_n$, these inequalities prove
\eqref{eq:fourth-moments}.
\end{proof}

\section{Spherical confinement and the expectation}
\label{sec:sandwich}

We first prove that the three models contain $B(r)$ with
high probability and use the lattice point enumerator of $B(r)$ and
$B(R)$ to estimate their expectations.
Here $K_k=\conv \lbrace x_1,\ldots,x_k \rbrace$ is formed from $k$ independent points
with law $\Psi$, whereas $K'_{n,k}$ is formed from $k$ independent points
with law $\Psi'$. The parameter $n$, the radii $r,R$, and the truncated
law $\Psi'$ are fixed as $k$ varies. Finally, $X(n)$ is the Poisson process
with intensity $n\Psi'$ and $\Pi_n=\conv X(n)$.

\subsection{The spherical sandwich}

The following proof adapts the confinement argument of
B\'ar\'any and Vu \cite[Section~9]{BV} to the radii
\eqref{eq:radii}. We give the details to obtain the error below
uniformly for all sample sizes $k\geq n/2$, for both sampling laws,
and for the Poisson model.

\begin{lemma}\label{lem:sandwich}
There are constants $c_d,C_d>0$ such that, with
\begin{equation}\label{eq:sandwich-error}
 \delta_n=C_d(\log n)^d\exp(-c_d(\log n)^{3/2}),
\end{equation}
we have, for all sufficiently large $n$ and every integer $k\geq n/2$,
\begin{align}
 \P(B(r)\not\subset K_k)&\leq\delta_n,
 \label{eq:sandwich-binomial}\\
 \P(B(r)\not\subset K'_{n,k})&\leq\delta_n,
 \label{eq:sandwich-truncated}\\
 \P(B(r)\not\subset\Pi_n)&\leq\delta_n.
 \label{eq:sandwich-poisson}
\end{align}
In addition,
\begin{equation}\label{eq:sandwich-outer}
 \P(K_n\not\subset B(R))\leq C_d(\log n)^{-C_0}.
\end{equation}
For the truncated models the outer inclusion is deterministic.
In particular, if
\begin{equation}\label{eq:good-event}
 B=\{B(r)\subset\Pi_n\subset B(R)\},
\end{equation}
then $\P(B^c)\leq\delta_n$.
\end{lemma}

\begin{proof}
To prove that the convex hull contains $B(r)$, it is enough
to show that, for every $u\in S^{d-1}$, some sample point $x$
satisfies $\langle x,u\rangle\geq r$. We will reduce this
to finitely many directions.

\medskip

Choose a deterministic maximal $R^{-2}$-separated set
$\mathcal U_n\subset S^{d-1}$. By maximality, for every
$u\in S^{d-1}$ there is $v\in\mathcal U_n$ such that
$\norm{u-v}\leq R^{-2}$.
The balls of radius $R^{-2}/2$ about the points of $\mathcal U_n$
have disjoint interiors and lie in $B(1+R^{-2}/2)$.
Comparing their total volume with that of this ball gives
\[
 \#\mathcal U_n\leq(1+2R^2)^d
 \leq C_dR^{2d}\leq C_d(\log n)^d.
\]

Changing a direction by at most $R^{-2}$ changes the projection
of a point in $B(R)$ by at most $R^{-1}$. Indeed, let
$u\in S^{d-1}$ and choose $v\in\mathcal U_n$ with
$\norm{u-v}\leq R^{-2}$, using the net property. For every
$x\in B(R)$, Cauchy--Schwarz gives
\[
 |\langle x,u\rangle-\langle x,v\rangle|
 =|\langle x,u-v\rangle|
 \leq\norm{x}\norm{u-v}
 \leq R R^{-2}=R^{-1}.
\]
We therefore put $\alpha_n=r+2/R$. If a point $x\in B(R)$
satisfies $\langle x,v\rangle\geq\alpha_n$, then
\[
 \langle x,u\rangle\geq\alpha_n-R^{-1}
 =r+R^{-1}>r.
\]
Thus the choice of $\alpha_n$ leaves a positive margin after
replacing a net direction by any direction within distance $R^{-2}$.

For each $v\in\mathcal U_n$, consider the cap
\[
 \mathcal C_n(v)=\{x\in B(R):\langle x,v\rangle\geq\alpha_n\}.
\]
Suppose a finite configuration has at least one point $x_v$ in each
$\mathcal C_n(v)$. For any $u\in S^{d-1}$, choose $v\in\mathcal U_n$ with
$\norm{u-v}\leq R^{-2}$. Then
\[
 \langle x_v,u\rangle
 \geq\langle x_v,v\rangle-\norm{x_v}\norm{u-v}
 \geq r+2/R-1/R>r.
\]
Thus, if each $\mathcal C_n(v)$ contains a point of the
configuration, the support function of the
convex hull is at least $r+1/R>r$ in every direction. In particular,
the convex hull contains $B(r)$.

This argument uses only the points $x_v$, which lie in $B(R)$. This
matters for $K_k$, whose other sample points may lie outside $B(R)$.

\medskip

For large $n$, $\alpha_n\asymp\sqrt{\log n}$ and
$\alpha_n^2=r^2+4r/R+4/R^2\leq r^2+5$.
In particular, $\alpha_n<R$ once $(c_0+4)\log\log n>5$, so the caps have
positive thickness. Moreover, the bound $\alpha_n^2\leq r^2+5$ and the definition
of $r$ give
\[
 e^{-\alpha_n^2/2}
 \geq e^{-5/2}e^{-r^2/2}
 =e^{-5/2}n^{-1}(\log n)^2.
\]
Together with $\alpha_n^{-1}\asymp(\log n)^{-1/2}$, this yields
the power $(\log n)^{3/2}$ in the following estimate. Lemma~\ref{lem:gaussian-tails} therefore gives
\[
 \Psi(\{x:\langle x,v\rangle\geq\alpha_n\})
 \geq c_d\alpha_n^{-1}e^{-\alpha_n^2/2}
 \geq c_dn^{-1}(\log n)^{3/2}.
\]
Since
\[
 \mathcal C_n(v)
 =\{x:\langle x,v\rangle\geq\alpha_n\}\cap B(R),
\]
we have
\[
 \Psi(\mathcal C_n(v))
 \geq
 \Psi(\{x:\langle x,v\rangle\geq\alpha_n\})
 -\Psi(B(R)^c).
\]
Using \eqref{eq:outer-tail}
shows, uniformly over the net, that
\begin{equation}\label{eq:cap-mass}
 \Psi(\mathcal C_n(v))\geq c_dn^{-1}(\log n)^{3/2}.
\end{equation}
The subtraction is valid with a positive constant because the removed
mass is $O_d(n^{-1}(\log n)^{-C_0})$.
Since $\mathcal C_n(v)\subset B(R)$ and $\Psi(B(R))\leq1$,
\[
 \Psi'(\mathcal C_n(v))
 =\frac{\Psi(\mathcal C_n(v))}{\Psi(B(R))}
 \geq\Psi(\mathcal C_n(v)).
\]

For $k$ independent points of law $\Psi$ or $\Psi'$, the
probability that a given cap is empty is at most
\[
 (1-c_dn^{-1}(\log n)^{3/2})^k
 \leq\exp(-c_d(k/n)(\log n)^{3/2})
 \leq\exp(-c_d(\log n)^{3/2}),
\]
where the final constant incorporates $k/n\geq1/2$.
For $X(n)$, the probability that $\mathcal C_n(v)$ contains
no Poisson point is
$\exp(-n\Psi'(\mathcal C_n(v)))\leq\exp(-c_d(\log n)^{3/2})$.

The deterministic implication proved above gives
\[
 \{B(r)\not\subset K_k\}
 \subseteq
 \bigcup_{v\in\mathcal U_n}
 \bigcap_{j=1}^k\{x_j\notin\mathcal C_n(v)\}.
\]
For $K'_{n,k}$, replace $x_j$ by $x'_{n,j}$ in this inclusion.
For $\Pi_n$, an empty cap is the event
$\{X(n)(\mathcal C_n(v))=0\}$. Applying the union bound and the
preceding empty-cap estimates therefore bounds each of the three
inner-containment failure probabilities by
\[
 \#\mathcal U_n\exp(-c_d(\log n)^{3/2})
 \leq C_d(\log n)^d\exp(-c_d(\log n)^{3/2})
 =\delta_n.
\]
This proves \eqref{eq:sandwich-binomial},
\eqref{eq:sandwich-truncated} and \eqref{eq:sandwich-poisson}.

Finally, \eqref{eq:sandwich-outer} follows from the union bound over the
$n$ Gaussian sample points and \eqref{eq:outer-tail}. The truncated
process and samples are supported on $B(R)$ by definition, which
proves the remaining assertions.
\end{proof}

\subsection{The expectation}

We now use Lemma~\ref{lem:sandwich} to estimate the expectation
by comparison with the lattice counts in $B(r)$ and $B(R)$. For the original Gaussian model, the moment estimate controls
the contribution to the expectation from the event
$\{K_n\not\subset B(R)\}$. The resulting estimate is the lattice
analogue of the classical asymptotic formula
$\E\vol_d(K_n)=\kappa_d(2\log n)^{d/2}(1+o(1))$ given, for instance,
in \cite[(1.2)]{CY}.

\begin{proposition}\label{prop:expectation}
For $P_n=K_n,K'_n$ or $\Pi_n$,
\begin{equation}\label{eq:expectation-all}
 \E G_d(P_n)=\kappa_d(2\log n)^{d/2}
             +O_d((\log n)^{(d-1)/2}).
\end{equation}
\end{proposition}

\begin{proof}
By Lemma~\ref{lem:sandwich}, all three models satisfy
$\P(B(r)\subset P_n)\geq1-\delta_n$, with $\delta_n$ defined
in \eqref{eq:sandwich-error}. Hence
\[
 \E G_d(P_n)\geq G_d(B(r))(1-\delta_n).
\]
For the truncated models the deterministic upper bound is
$\E G_d(P_n)\leq G_d(B(R))$.
For $t=r$ or $t=R$, we have $t^2=2\log n+O_d(\log\log n)$.
The mean value theorem applied to $s\mapsto s^{d/2}$ on the interval
with endpoints $2\log n$ and $t^2$ gives
\[
 t^d=(2\log n)^{d/2}
       +O_d((\log n)^{(d-2)/2}\log\log n).
\]
Lemma~\ref{lem:ball-count} therefore yields, for both radii,
\[
 G_d(B(t))=\kappa_d(2\log n)^{d/2}
          +O_d((\log n)^{(d-1)/2}),
\]
because $t^{d-1}=O_d((\log n)^{(d-1)/2})$ and
$\log\log n=o(\sqrt{\log n})$.
Also $G_d(B(r))\delta_n=o((\log n)^{(d-1)/2})$, by the exponential
decay in \eqref{eq:sandwich-error}. The two bounds prove
\eqref{eq:expectation-all} for the truncated models.

For the untruncated model, let $F_n=\{K_n\subset B(R)\}$.
By \eqref{eq:sandwich-outer},
$\P(F_n^c)\leq C_d(\log n)^{-C_0}$.
Splitting the expectation according to $F_n$ and applying
Cauchy--Schwarz on its complement gives
\begin{align*}
 \E G_d(K_n) &
 =\E\bigl[G_d(K_n)\ind_{F_n}\bigr]
  +\E\bigl[G_d(K_n)\ind_{F_n^c}\bigr]
  \\
  & \leq G_d(B(R))+
 \norm{G_d(K_n)}_2\P(F_n^c)^{1/2}
  \\
  & \leq G_d(B(R))+O_d((\log n)^{d/2-C_0/2}).
\end{align*}
Here Lemma~\ref{lem:moments} bounds the $L^2$ norm, and
$d/2-C_0/2=-d/2-5<(d-1)/2$, since $C_0=2d+10$.
Thus the additional error is absorbed by the stated remainder.
Together with the same lower bound, this proves
\eqref{eq:expectation-all} for $K_n$ as well.
\end{proof}

This proves the expectation part of Theorem~\ref{thm:main} for the
original model, as well as the corresponding estimates for the auxiliary
models. The normal approximations below use the actual means and
variances.

\section{A lower bound for the Poisson variance}
\label{sec:variance}

The lower bound rests on finding a large collection of lattice
points whose membership in $\Pi_n$ is genuinely random. Points in
the inner ball belong to the hull with high probability, while those
outside $B(R)$ cannot belong to it. We shall see that a suitable
intermediate radius is obtained by taking its square to be an odd
integer within distance one of $2\log n-\log\log n$.

For each point $z$ on this sphere, we prove that $\P(z\in\Pi_n)$
is bounded away from both zero and one, uniformly in $z$ and all
sufficiently large $n$. Consequently, the inclusion indicator of
each lattice point on the sphere has variance bounded below by a
positive constant. Jacobi's four-square formula supplies sufficiently
many such points. Positive association then bounds the variance
of the full Poisson lattice count below by the sum of their
individual variances.

Throughout this section, $X(n)$ is the Poisson process with intensity
$n\Psi'$, where $\Psi'(A)=\Psi(A\cap B(R))/\Psi(B(R))$, and
$\Pi_n=\conv X(n)$.

\subsection{Lattice points on spheres of odd squared radius}

For the variance lower bound, we will sum the variances of $\ind_{\{z\in\Pi_n\}}$ over lattice points lying on the same
sphere centred at the origin. To obtain a useful lower bound,
this sphere must contain sufficiently many lattice points, so
we first estimate their number when the squared radius is
a positive odd integer.

\medskip

For integers $k\geq1$ and $m\geq0$, write
\[
 r_k(m)=\#\{z\in\Z^k:\norm{z}^2=m\}.
\]
In particular, $r_k(0)=1$, since the zero vector is its only representation.
Jacobi's four-square formula \cite[equation~(1.1)]{Hirschhorn},
with signs and order counted, states that
\begin{equation}\label{eq:jacobi}
 r_4(m)=8\sum_{\substack{a\mid m\\4\nmid a}}a
 \qquad(m\geq1).
\end{equation}
In particular,
\begin{equation}\label{eq:r4-upper}
 r_4(m)\leq8\sum_{a\mid m}a\qquad(m\geq1),
\end{equation}
and
\begin{equation}\label{eq:r4-lower}
 r_4(m)\geq8m\qquad(m\geq1\text{ odd}).
\end{equation}
Indeed, for odd $m$ all its positive divisors are odd, and the term
$a=m$ occurs in \eqref{eq:jacobi}.
The restriction to odd $m$ is useful already in dimension four.
For example, \eqref{eq:jacobi} gives $r_4(4^j)=24$ for every $j\geq1$,
so a lower bound proportional to $m$ cannot hold for all positive integers.

In dimension four the next lemma follows directly from
\eqref{eq:r4-lower}. For $d\geq5$ it is also a consequence of the
estimates recalled in \cite[Section~2.1]{BourgainRudnick} and
\cite{Gross}. We give an elementary proof using the four-square formula.

\begin{lemma}\label{lem:odd-sphere}
For each fixed $d\geq4$ there is $c_d>0$ such that
\[
 r_d(m)\geq c_dm^{(d-2)/2}
\]
for every positive odd integer $m$.
\end{lemma}

\begin{proof}
Fix a positive odd integer $m$. For $d=4$, the assertion is
\eqref{eq:r4-lower}. Suppose therefore that $d>4$, and put
$k=d-4$.

We first choose the last $k$ coordinates of a lattice point.
Writing the point as $(x,y)\in\Z^4\times\Z^k$, the equation
$\norm{x}^2+\norm{y}^2=m$ shows that, for each fixed $y$ with
$\norm{y}^2\leq m$, there are exactly
$r_4(m-\norm{y}^2)$ possible choices of $x$. Hence
\[
    r_d(m)
    =
    \sum_{\substack{y\in\Z^k\\ \norm{y}^2\leq m}}
    r_4(m-\norm{y}^2).
\]

We will retain only those vectors $y$ whose coordinates are even
and which satisfy $\norm{y}^2\leq m/2$. These two conditions
ensure that $m-\norm{y}^2$ is a positive odd integer at least
$m/2$, since $\norm{y}^2$ is divisible by four and $m$ is odd.
Thus \eqref{eq:r4-lower} gives
\[
    r_4(m-\norm{y}^2)
    \geq 8(m-\norm{y}^2)
    \geq 4m
\]
for every such vector. It remains to exhibit sufficiently many
choices of $y$ satisfying both conditions.

Set
\[
    t=\sqrt{\frac{m}{8k}},
    \qquad
    \mathcal Y_m=
    \left\{
        2a:\ a\in\Z^k,\ |a_j|\leq t
        \text{ for }1\leq j\leq k
    \right\}.
\]
Every vector in $\mathcal Y_m$ has even coordinates. The choice
of $t$ also gives, for $y=2a\in\mathcal Y_m$,
\[
    \norm{y}^2
    =4\sum_{j=1}^k a_j^2
    \leq4kt^2
    =\frac m2.
\]
Therefore every vector in $\mathcal Y_m$ contributes at least
$4m$ to the representation count above.

Each coordinate $a_j$ has $2\floor{t}+1$ possible integer
values, so
\[
    \#\mathcal Y_m
    =(2\floor{t}+1)^k
    \geq t^k
    =(8k)^{-k/2}m^{k/2}.
\]
To see that $2\floor{t}+1\geq t$ for every $t\geq0$, observe that
the left-hand side is one for $t<1$ and that $\floor{t}\geq t/2$
for $t\geq1$.

Distinct choices of $y$ give distinct lattice points $(x,y)$.
Consequently,
\[
    r_d(m)
    \geq
    \sum_{y\in\mathcal Y_m}r_4(m-\norm{y}^2)
    \geq4m\,\#\mathcal Y_m
    \geq4(8k)^{-k/2}m^{(d-2)/2},
\]
where we used $k=d-4$ in the last exponent. Thus, the constant depends
only on $d$, as required.
\end{proof}

We seek a radius $\tau>0$ whose square is an odd integer, so that
Lemma~\ref{lem:odd-sphere} applies, and for which
$ne^{-\tau^2/2}/\tau$ stays bounded above and below by positive
constants. By Lemma~\ref{lem:gaussian-tails}, this quantity is comparable to
$n(1-\Phi(\tau))$, the expected number of points of the original
Gaussian sample whose projection in a fixed unit direction
exceeds $\tau$.

The condition $ne^{-\tau^2/2}/\tau\asymp1$ is equivalent to
$\tau^2+2\log\tau=2\log n+O(1)$, which gives
$\tau^2=2\log n-\log\log n+O(1)$. The following choice meets
both requirements.

For each sufficiently large $n$, choose a positive odd integer $m_n$ such
that
\begin{equation}\label{eq:critical-radius}
 |m_n-(2\log n-\log\log n)|\leq1,\qquad \tau=\sqrt{m_n}.
\end{equation}
We call $\tau$ the \emph{critical radius} and
$\{z\in\R^d:\norm{z}^2=m_n\}$ the \emph{critical sphere}.
Such a choice is possible because consecutive odd integers are distance
two apart. For all sufficiently large $n$, these radii satisfy
\begin{equation}\label{eq:critical-scale}
 r^2<m_n<R^2,\qquad
 \frac{ne^{-m_n/2}}{\tau}\asymp_d1.
\end{equation}
For the first relation, the two gaps are at least $3\log\log n-1$ and
$(c_0+1)\log\log n-1$, respectively, and are positive for large $n$. For the
second, write $m_n=2\log n-\log\log n+\theta_n$ with $|\theta_n|\leq1$.
Then
\[
 e^{-m_n/2}=n^{-1}(\log n)^{1/2}e^{-\theta_n/2}
 \asymp n^{-1}(\log n)^{1/2},\qquad
 \tau\asymp\sqrt{\log n}.
\]

\subsection{Non-degenerate inclusion probabilities}

We show that, for each fixed $z$ on the critical sphere, both
$\P(z\in\Pi_n)$ and $\P(z\notin\Pi_n)$ are bounded below by a
positive constant depending only on $d$. If the closed
half-space opposite the origin, bounded by the tangent
hyperplane to $B(\tau)$ at $z$, contains no Poisson points,
then $z\notin\Pi_n$. To obtain $z\in\Pi_n$, we construct
$d+1$ disjoint regions such that any choice of one point from
each has $z$ in its convex hull, and consider the event that
each region contains a Poisson point.

The critical scale and the use of small simplices near the Gaussian
boundary follow the geometric construction in \cite[Section~5]{BV}.
Here we adapt the construction to force the inclusion of a prescribed
point, and choose an odd squared radius to use the arithmetic estimate
above. In the original Gaussian model, rotational invariance implies
that $\P(z\in K_n)$ depends only on $\norm{z}$. Kabluchko and
Zaporozhets \cite[Theorem~1.2]{KZ} give an explicit formula for
the complementary probability. Such probabilities determine the mean
by summation over the lattice. For the variance we also have to
control the dependence between inclusion events at different points.
In the Poisson model, positive association will allow us to obtain a
lower bound without computing these joint probabilities.

Recall that $\tau=\sqrt{m_n}$ is the critical radius, with $m_n$ odd and
$|m_n-(2\log n-\log\log n)|\leq1$, as in \eqref{eq:critical-radius}.

\begin{lemma}\label{lem:critical-inclusion}
There is $c_d>0$ such that, for all sufficiently large $n$ and every
$z\in\R^d$ with $\norm{z}=\tau$,
\[
 c_d\leq\P(z\in\Pi_n)\leq1-c_d.
\]
\end{lemma}

\begin{proof}
Fix $z=\tau u$ with $\norm{u}=1$. For the upper bound, consider the
closed half-space
\[
 H_z=\{x\in\R^d:\langle x,u\rangle\geq\tau\}.
\]
If $X(n)(H_z)=0$, all points of the finite configuration have
projection strictly less than $\tau$, so $z\notin\Pi_n$.
By \eqref{eq:projection-tail}, $\Psi(B(R))\geq1/2$ and
\eqref{eq:critical-scale},
\[
 n\Psi'(H_z)\leq\frac{n}{\Psi(B(R))}\Psi(H_z)
 \leq C_d\frac{ne^{-m_n/2}}{\tau}\leq C_d.
\]
Since $\P(X(n)(H_z)=0)=e^{-n\Psi'(H_z)}$, we obtain
$\P(z\notin\Pi_n)\geq e^{-C_d}$.

For the lower bound, we construct $d+1$ pairwise disjoint regions
$A_0,\ldots,A_d$, with $n\Psi'(A_i)$ bounded below by a
positive constant depending only on $d$ for every $i$, such
that every choice
$x_i\in A_i$ satisfies $z\in\conv\{x_0,\ldots,x_d\}$.
The probability that each of these regions contains at least
one point of $X(n)$ will then give the desired bound.

We first construct a simplex containing the origin in its
interior, and then apply an affine transformation that
sends the origin to $z$.

Choose the vertices $v_1,\ldots,v_d$ of a regular
$(d-1)$-dimensional simplex in $u^\perp$, centred at zero and
normalized by $\norm{v_i}=1$. For each $u$, use an isometric copy
of one fixed simplex in $\R^{d-1}$. On $u^\perp\times\R$, use the
norm $(\norm{y}^2+s^2)^{1/2}$ for $(y,s)$, and put
\[
 p_0=(0,1),\qquad p_i=(v_i,-1)\quad(1\leq i\leq d).
\]
The points $p_1,\ldots,p_d$ affinely span
$u^\perp\times\{-1\}$, while $p_0$ lies outside that hyperplane.
Thus $p_0,\ldots,p_d$ are affinely independent. Since
$\sum_{i=1}^d v_i=0$, we have
\[
 0=\frac12p_0+\frac1{2d}\sum_{i=1}^d p_i,
\]
so the origin lies in the interior of their simplex.

For affinely independent vertices $q_0,\ldots,q_d$, the barycentric
coordinates of the origin are the unique solution of the linear system
\[
 \sum_{i=0}^d\lambda_i q_i=0,
 \qquad \sum_{i=0}^d\lambda_i=1.
\]
The matrix of this system is invertible when $q_i=p_i$ for
every $i$, since the points $p_0,\ldots,p_d$ are affinely
independent. It remains invertible when each $q_i$ is
sufficiently close to $p_i$. Its solution
therefore depends continuously on the vertices. At the original
tuple, the coordinates are $1/2,1/(2d),\ldots,1/(2d)$, all strictly
positive. Hence we can choose $\zeta_d>0$ so that every choice
$q_i\in B(p_i,\zeta_d)$ remains affinely independent and has strictly
positive barycentric coordinates for the origin. By decreasing
$\zeta_d$ if necessary, we also make these closed balls pairwise
disjoint. The same choice works for every $u$, since the constructions
are isometric copies of a fixed one. In particular,
\[
 0\in\conv\{q_0,\ldots,q_d\}
 \qquad\text{whenever }q_i\in B(p_i,\zeta_d)\text{ for all }i.
\]
We now place these neighbourhoods around $z=\tau u$ so that
\[
    c_d\psi(z)\leq\psi(x)\leq C_d\psi(z)
\]
for every point $x$ in them, with positive constants depending
only on $d$.
For bounded $s\in\R$, a displacement $(s/\tau)u$ changes the
squared norm by
\[
 \left\|z+\frac{s}{\tau}u\right\|^2-\|z\|^2
 =2s+\frac{s^2}{\tau^2},
\]
which remains bounded as $n$ grows.
A bounded displacement $y\in u^\perp$ changes the squared norm
by $\|y\|^2$, so no rescaling is needed in the orthogonal
directions. We therefore define
\[
 T_z(y,s)=z+y+\frac{s}{\tau}u,
 \qquad (y,s)\in u^\perp\times\R,
\]
and set $A_i=T_z(B(p_i,\zeta_d))$. In orthonormal coordinates on
$u^\perp$, the linear part of $T_z$ preserves the first $d-1$
coordinates and multiplies the last coordinate by $1/\tau$.
It is therefore invertible and its Jacobian has absolute value
$1/\tau$. In particular,
\[
    \vol_d(A_i)=\frac{\kappa_d\zeta_d^d}{\tau}.
\]
For fixed $z$, the sets $A_i$ are deterministic and
pairwise disjoint.

For $(y,s)\in B(p_i,\zeta_d)$, we have
$|s|+\norm{y}\leq C_d$, uniformly in $i$ and $u$. Since $m_n\geq1$,
\begin{equation}\label{eq:template-norm}
 \norm{T_z(y,s)}^2
 =m_n+2s+\frac{s^2}{m_n}+\norm{y}^2
 \leq m_n+C_d.
\end{equation}
As $R^2-m_n\to\infty$, all the sets $A_i$ lie in $B(R)$ for
sufficiently large $n$, uniformly over $z$ on the critical sphere.
Changing variables gives
\[
 n\Psi'(A_i)
 =\frac{ne^{-m_n/2}}
 {(2\pi)^{d/2}\Psi(B(R))\tau}
 \int_{B(p_i,\zeta_d)}
 \exp\left(-s-\frac{s^2}{2m_n}-\frac{\norm{y}^2}{2}\right)
 \,dy\,ds,
\]
where $dy$ is Lebesgue measure on $u^\perp$.
The bounds $|s|+\norm{y}\leq C_d$ and $m_n\geq1$ imply
\[
 \left|-s-\frac{s^2}{2m_n}-\frac{\norm{y}^2}{2}\right|\leq C_d.
\]
Each integration domain has volume $\kappa_d\zeta_d^d>0$.
Thus the integral is bounded above and below by positive constants
depending only on $d$, uniformly in $i$, $u$ and all sufficiently
large $n$. Together with \eqref{eq:critical-scale} and
$1/2\leq\Psi(B(R))\leq1$, this proves
$n\Psi'(A_i)\asymp_d1$.

Fix $a_d>0$, depending only on $d$, such that
$n\Psi'(A_i)\geq a_d$ for every $i=0,\ldots,d$, every $z$
on the critical sphere and all sufficiently large $n$.
If each $A_i$ contains at least one point of $X(n)$,
choose one point $x_i\in A_i$
and write $x_i=T_z(q_i)$ with $q_i\in B(p_i,\zeta_d)$.
By the choice of $\zeta_d$, the origin belongs to
$\conv\{q_0,\ldots,q_d\}$. Since $T_z$ is affine,
\[
 z=T_z(0)\in\conv\{x_0,\ldots,x_d\}\subseteq\Pi_n.
\]
The Poisson counts in the disjoint deterministic sets $A_i$ are
independent. Therefore
\begin{align*}
 \P(z\in\Pi_n)
 &\geq\P\left(\bigcap_{i=0}^d\{X(n)(A_i)\geq1\}\right)\\
 &=\prod_{i=0}^d\left(1-e^{-n\Psi'(A_i)}\right)\\
 &\geq(1-e^{-a_d})^{d+1}>0.
\end{align*}
This proves the lower bound.
\end{proof}

We now combine the two preceding ingredients. The critical sphere
contains many lattice points, and the inclusion indicator of each
such point has variance bounded below by a positive constant.
The regions $A_0,\ldots,A_d$ used in the proof of
Lemma~\ref{lem:critical-inclusion} need only be disjoint for a
single prescribed $z$. The regions constructed for different points
may overlap. Positive association ensures that the corresponding
covariances are nonnegative, so we can retain just the individual
variances on this sphere.

\begin{proposition}[Poisson variance]\label{prop:poisson-variance}
For all sufficiently large $n$,
\begin{equation}\label{eq:poisson-variance}
 \var G_d(\Pi_n)\geq c_d(\log n)^{(d-2)/2}.
\end{equation}
\end{proposition}

\begin{proof}
Since $\Pi_n\subset B(R)$, its lattice point enumerator is the finite sum
\[
 G_d(\Pi_n)=\sum_{z\in\Z^d\cap B(R)} I_z,
 \qquad I_z=\ind_{\{z\in\Pi_n\}}.
\]
Every $I_z$ is a bounded increasing functional of the Poisson
configuration and is measurable by
Subsection~\ref{subsec:measurability}.
Lemma~\ref{lem:association} therefore gives
$\cov(I_z,I_w)\geq0$ for all $z,w$.
Since $m_n<R^2$, all lattice points on the critical sphere occur
in the above finite sum. Expanding the variance and retaining
only their diagonal terms yields
\[
 \var G_d(\Pi_n)
 \geq\sum_{\substack{z\in\Z^d\\\norm{z}^2=m_n}}\var I_z
 \geq c_d r_d(m_n)
 \geq c_d m_n^{(d-2)/2}
 \geq c_d(\log n)^{(d-2)/2}.
\]
Writing $p_z=\P(z\in\Pi_n)$, we have
$\var I_z=p_z(1-p_z)$.
Lemma~\ref{lem:critical-inclusion} bounds both $p_z$ and $1-p_z$
below by a positive constant uniformly on the critical sphere,
which gives the second inequality.
The third inequality follows from Lemma~\ref{lem:odd-sphere}.
\end{proof}

\section{The first coupling}
\label{sec:first-coupling}

The law $\Psi'$ is the normalized restriction of $\Psi$ to $B(R)$.
In particular, conditional on $x_j\in B(R)$, the point $x_j$ already
has the desired law. Following \cite[Section~7]{BV}, we can therefore
couple the two samples by keeping each point in $B(R)$ and resampling
only the points outside $B(R)$, independently according to $\Psi'$.

The choice of $R$ makes resampling unlikely. Indeed, by
\eqref{eq:outer-tail} the expected number of points among
$x_1,\ldots,x_n$ outside $B(R)$ is at most $C_d(\log n)^{-C_0}$,
where $C_0=2d+10$. On the event that no point is resampled, the two
hulls coincide. On the complementary event there is no deterministic
bound on $G_d(K_n)$, so we use the moment estimates of
Lemma~\ref{lem:moments} to control the errors in the mean and variance.

\begin{proposition}\label{prop:first-coupling}
For all sufficiently large $n$, there is a coupling of $K_n$ and $K'_n$
for which
\begin{equation}\label{eq:first-equality}
 \P(K_n\ne K'_n)\leq p_n:=C_d(\log n)^{-C_0}.
\end{equation}
Moreover, with $Y_n=G_d(K_n)$ and $Y'_n=G_d(K'_n)$,
\begin{align}
 \sup_s|\P(Y_n\leq s)-\P(Y'_n\leq s)|
 &\leq p_n,\label{eq:first-cdf}\\
 |\E Y_n-\E Y'_n|
 &=O_d((\log n)^{d/2-C_0/2})
 =O_d((\log n)^{-d/2-5}),\label{eq:first-mean}\\
 |\var Y_n-\var Y'_n|
 &=O_d((\log n)^{d-C_0/2})
 =O_d((\log n)^{-5}).\label{eq:first-variance}
\end{align}
\end{proposition}

\begin{proof}
Take independent pairs $(x_j,z'_{n,j})$, where $x_j$ has law $\Psi$,
$z'_{n,j}$ has law $\Psi'$, and the two entries of each pair are
independent. Define
\[
 x'_{n,j}=
 \begin{cases}
 x_j,& \text{ if }x_j\in B(R),\\
 z'_{n,j},&\text{ if }x_j\notin B(R).
 \end{cases}
\]
For every Borel set $A$,
\[
 \P(x'_{n,j}\in A)
 =\Psi(A\cap B(R))+(1-\Psi(B(R)))\Psi'(A)
 =\Psi'(A).
\]
Independence of the pairs gives independence of the truncated points.

Let
\[
 E_n=\bigcap_{j=1}^{n}\{x_j\in B(R)\}.
\]
On the measurable event $E_n$, we have $x'_{n,j}=x_j$ for every
$j=1,\ldots,n$. Hence $K_n=K'_n$ and $Y_n=Y'_n$ on $E_n$.
The union bound and \eqref{eq:outer-tail} give
\[
 \P(E_n^c)
 \leq n\bigl(1-\Psi(B(R))\bigr)
 \leq p_n.
\]
This proves \eqref{eq:first-equality}.

By Lemma~\ref{lem:moments} and the monotonicity of $L^p$ norms
on a probability space,
\[
 \norm{Y_n}_2+\norm{Y'_n}_2
 \leq \norm{Y_n}_4+\norm{Y'_n}_4
 \leq C_d(\log n)^{d/2}.
\]
Applying Lemma~\ref{lem:comparison} with $E=E_n$ and using
$\P(E_n^c)\leq p_n$, we obtain
\begin{align*}
 \sup_{s\in\R}
 \bigl|\P(Y_n\leq s)-\P(Y'_n\leq s)\bigr|
 &\leq p_n,\\
 |\E Y_n-\E Y'_n|
 &\leq C_d(\log n)^{d/2}p_n^{1/2}
 =O_d((\log n)^{d/2-C_0/2}),\\
 |\var Y_n-\var Y'_n|
 &\leq C_d(\log n)^d p_n^{1/2}
 =O_d((\log n)^{d-C_0/2}).
\end{align*}
These are \eqref{eq:first-cdf}--\eqref{eq:first-variance},
with the final powers following from $C_0=2d+10$.
\end{proof}

Once the variance lower bounds have been established in
Section~\ref{sec:second-coupling}, these estimates will allow us
to compare the normal approximation errors for $G_d(K_n)$ and
$G_d(K'_n)$, each centred by its own mean and divided by its own
standard deviation.

\section{The second coupling}
\label{sec:second-coupling}

We couple $K'_n$ and $\Pi_n$ using the same infinite sequence of points
with law $\Psi'$ and an independent Poisson sample size $n'$. With high
probability, $n'$ lies in a window of size about $\sqrt{n\log n}$ around
$n$. We show that, with high probability, the convex hulls agree
throughout this window. The initial points already generate a hull
containing $B(r)$, and all the points added during the window lie
inside this ball on the event considered below. This gives the
comparisons needed to transfer the variance lower bound and
the normal approximation from $\Pi_n$ to $K'_n$.

\subsection{Comparison of the two models}

The comparison of sample sizes follows the geometric principle used
in \cite[Section~8, in particular Lemma~8.4]{BV}. Once a common
initial hull contains the inner ball, adding points in that ball
leaves the hull unchanged.

Let
\begin{equation}\label{eq:poisson-window}
 w_n=\ceil{\sqrt{8n\log n}},\qquad k_n=n-w_n.
\end{equation}
The half-width $w_n$ is larger than the standard deviation $\sqrt n$
of $n'$ by a factor of order $\sqrt{\log n}$. The factor $8$ under
the square root ensures that $\P(|n'-n|>w_n)=O(n^{-2})$.
Since $w_n/n\to0$, we have
$k_n\geq n/2$ for sufficiently large $n$.
On the event $|n'-n|\leq w_n$, both sample sizes $n$ and $n'$
lie in $[k_n,n+w_n]$. We therefore use the first $k_n$ points
as a common initial sample and control all subsequent points
up to index $n+w_n$.

We work with the joint construction \eqref{eq:poisson-representation}
throughout this section. Thus $K'_n$ uses the first $n$ points of the
sequence, and $\Pi_n$ uses its first $n'$ points, with $n'$ independent
of the sequence. The counting measure $X(n)$ in that construction has
the Poisson law of intensity $n\Psi'$, as recorded in
Section~\ref{sec:strategy}. In particular, we use the same truncation
radius $R$ for every sample size in this construction.

For the sample size we use the Poisson concentration bound in
\cite[Theorem~1, equation~(3)]{Canonne}. If
$N\sim\operatorname{Po}(\lambda)$ with $\lambda>0$, then
\[
 \P(|N-\lambda|\geq x)
 \leq 2\exp\!\left(-\frac{x^2}{2(\lambda+x)}\right),
 \qquad x>0.
\]
We apply this bound with $\lambda=n$ and $x=w_n$.

\begin{proposition}\label{prop:second-coupling}
For all sufficiently large $n$, the joint construction
\eqref{eq:poisson-representation} satisfies
\begin{equation}\label{eq:second-equality}
 \P(K'_n\ne\Pi_n)\leq\beta_n,
 \qquad
 \beta_n=C_d n^{-1/2}(\log n)^{(d+3)/2}+\delta_n+2n^{-2},
\end{equation}
where $\delta_n=C_d(\log n)^d\exp(-c_d(\log n)^{3/2})$ is the confinement
error in \eqref{eq:sandwich-error}. Here $K'_n\ne\Pi_n$ means that the
two convex hulls, as subsets of $\R^d$, differ on that probability space.
Consequently, with $T=G_d(B(R))$, the lattice counts
$G_d(K'_n)$ and $G_d(\Pi_n)$ satisfy
\begin{align}
 \sup_s|\P(G_d(K'_n)\leq s)-\P(G_d(\Pi_n)\leq s)|
 &\leq\beta_n,\label{eq:second-cdf}\\
 |\E G_d(K'_n)-\E G_d(\Pi_n)|
 &\leq T\beta_n,\label{eq:second-mean}\\
 |\var G_d(K'_n)-\var G_d(\Pi_n)|
 &\leq3T^2\beta_n.\label{eq:second-variance}
\end{align}
In particular, $\beta_n$, $T\beta_n$ and $T^2\beta_n$ are
$o((\log n)^{-A})$ for every fixed $A>0$.
\end{proposition}

\begin{proof}
On this probability space we introduce the events
\begin{align*}
 \mathcal W_n&=\{|n'-n|\leq w_n\},\\
 \mathcal A_n&=\{B(r)\subset K'_{n,k_n}\},\\
 \mathcal B_n&=\bigcap_{j=k_n+1}^{n+w_n}
                    \{x'_{n,j}\in B(r)\}.
\end{align*}
We first establish the deterministic implication
\begin{equation}\label{eq:window-hull-equality}
 \mathcal W_n\cap\mathcal A_n\cap\mathcal B_n
 \subset\{K'_n=\Pi_n\}.
\end{equation}

On $\mathcal A_n\cap\mathcal B_n$, for every integer
$j\in[k_n,n+w_n]$ we have
\[
 K'_{n,j}
 =\conv\bigl(K'_{n,k_n}\cup
       \{x'_{n,i}:k_n<i\leq j\}\bigr)
 =K'_{n,k_n}.
\]
The last equality holds because every point in the additional set
belongs to $B(r)\subset K'_{n,k_n}$.
Thus, the convex hull does not change as we increase the
number of points from $k_n$ to $n+w_n$.
On $\mathcal W_n\cap\mathcal A_n\cap\mathcal B_n$, both $n$ and $n'$
belong to this interval, so
\[
 K'_n=K'_{n,n}=K'_{n,k_n}=K'_{n,n'}=\Pi_n.
\]
This proves \eqref{eq:window-hull-equality}. In particular, equality
of the hulls does not require $n'=n$ or equality of the generating
point configurations.

We now bound the probabilities of the three exceptional events
$\mathcal W_n^c$, $\mathcal A_n^c$ and $\mathcal B_n^c$.
For all sufficiently large $n$,
$w_n\leq n$, since $w_n/n\to0$. The Poisson concentration bound
stated above, together with $w_n^2\geq8n\log n$, gives
\[
 \P(\mathcal W_n^c)
 \leq 2\exp\!\left(-\frac{w_n^2}{2(n+w_n)}\right)
 \leq 2\exp\!\left(-\frac{w_n^2}{4n}\right)
 \leq 2n^{-2}.
\]

Lemma~\ref{lem:sandwich} applies uniformly to the truncated sample of
size $k_n\geq n/2$ and gives
\[
 \P(\mathcal A_n^c)
 =\P(B(r)\not\subset K'_{n,k_n})\leq\delta_n.
\]
Lemma~\ref{lem:gaussian-tails} at $r$, together with $\Psi(B(R))\geq1/2$,
implies
\begin{equation}\label{eq:inner-tail}
 \Psi'(\R^d\setminus B(r))
 \leq2\Psi(\R^d\setminus B(r))
 \leq C_d n^{-1}(\log n)^{(d+2)/2}.
\end{equation}
Indeed, $e^{-r^2/2}=n^{-1}(\log n)^2$ and
$r^{d-2}=O_d((\log n)^{(d-2)/2})$.
There are exactly $2w_n$ indices from $k_n+1$ to $n+w_n$, and
$w_n\leq C\sqrt{n\log n}$ for large $n$. Therefore
\[
 \P(\mathcal B_n^c)
 \leq2w_n\Psi'(\R^d\setminus B(r))
 \leq C_d n^{-1/2}(\log n)^{(d+3)/2}.
\]
Taking complements in \eqref{eq:window-hull-equality} and applying the
union bound gives
\[
 \P(K'_n\ne\Pi_n)
 \leq\P(\mathcal W_n^c)+\P(\mathcal A_n^c)+\P(\mathcal B_n^c)
 \leq\beta_n.
\]
The lattice counts agree on
$\mathcal W_n\cap\mathcal A_n\cap\mathcal B_n$, whose complement
has probability at most $\beta_n$. Both polytopes are contained in $B(R)$, since their points
have the truncated law $\Psi'$. Hence
\[
 0\leq G_d(K'_n),\,G_d(\Pi_n)\leq G_d(B(R))=T.
\]
Lemma~\ref{lem:comparison}, applied to these counts and the
event $\mathcal W_n\cap\mathcal A_n\cap\mathcal B_n$, therefore
gives \eqref{eq:second-cdf}--\eqref{eq:second-variance}.

\medskip

Finally, each of the three terms of $\beta_n$ is
$o((\log n)^{-A})$ for every fixed $A>0$. The first is
$C_d n^{-1/2}(\log n)^{(d+3)/2}$, the second is
$\delta_n=\exp(-c_d(\log n)^{3/2}+O_d(\log\log n))$, and the
third is $2n^{-2}$. Since $T=O_d((\log n)^{d/2})$, this remains
true after multiplication by $T$ or $T^2$.

\end{proof}

\subsection{Transfer of variance and normal approximation bounds}

\begin{cor}[Variance lower bounds for the binomial models]
\label{cor:binomial-variance}
For all sufficiently large $n$,
\begin{equation}\label{eq:binomial-variances}
 \var G_d(K'_n)\geq c_d(\log n)^{(d-2)/2},\qquad
 \var G_d(K_n)\geq c_d(\log n)^{(d-2)/2}.
\end{equation}
\end{cor}

\begin{proof}
Let $c>0$ be the constant in Proposition~\ref{prop:poisson-variance}.
Proposition~\ref{prop:second-coupling} gives, for sufficiently large $n$,
\begin{align*}
 \var G_d(K'_n)&\geq\var G_d(\Pi_n)-3T^2\beta_n\\
 &\geq c(\log n)^{(d-2)/2}-3T^2\beta_n
 \geq\tfrac12c(\log n)^{(d-2)/2},
\end{align*}
because $T^2\beta_n=o((\log n)^{(d-2)/2})$. Proposition~\ref{prop:first-coupling}
then gives
\begin{align*}
 \var G_d(K_n)&\geq\var G_d(K'_n)-C_d(\log n)^{-5}\\
 &\geq\tfrac12c(\log n)^{(d-2)/2}-C_d(\log n)^{-5}
 \geq\tfrac14c(\log n)^{(d-2)/2}.
\end{align*}
The last step uses $(\log n)^{-5}=o((\log n)^{(d-2)/2})$.
\end{proof}

Using the variance lower bounds obtained, we now reduce
normal approximation for the two binomial models to normal
approximation for the Poisson model.

\begin{cor}[Comparison of normal approximation errors]
\label{cor:normal-transfers}
Recall the target rate
$\varepsilon(n)=(\log n)^{-(d-2)/4}(\log\log n)^d$ from \eqref{eq:rate}. Then
\begin{align}
 \normalerror(G_d(K'_n))
 &\leq\normalerror(G_d(\Pi_n))+o(\varepsilon(n)),
 \label{eq:normal-second-transfer}\\
 \normalerror(G_d(K_n))
 &\leq\normalerror(G_d(K'_n))+o(\varepsilon(n)).
 \label{eq:normal-first-transfer}
\end{align}
\end{cor}

\begin{proof}

The two couplings need not be defined on the same probability space.
We can combine their estimates because $\normalerror(Y)$ depends
only on the law of $Y$. In particular, the value of
$\normalerror(G_d(K'_n))$ is the same in both couplings.

All three variances of $G_d(K_n)$, $G_d(K'_n)$ and $G_d(\Pi_n)$ are positive and bounded below by a constant
times $(\log n)^{(d-2)/2}$, by
Proposition~\ref{prop:poisson-variance} and
Corollary~\ref{cor:binomial-variance}.

First, take $Y=G_d(K'_n)$ and $Y'=G_d(\Pi_n)$ in the joint
construction \eqref{eq:poisson-representation}.
Proposition~\ref{prop:second-coupling} gives
$\P(Y\ne Y')\leq\beta_n$. Combining its mean and variance
estimates with $T=O_d((\log n)^{d/2})$ and the lower bound for
$\var Y'$, we obtain
\begin{align*}
 \frac{|\E Y-\E Y'|}{\sqrt{\var Y'}}
 &\leq \frac{T\beta_n}{\sqrt{\var Y'}}
 \leq C_d(\log n)^{(d+2)/4}\beta_n,\\
 \frac{|\var Y-\var Y'|}{\var Y'}
 &\leq \frac{3T^2\beta_n}{\var Y'}
 \leq C_d(\log n)^{(d+2)/2}\beta_n.
\end{align*}

Proposition~\ref{prop:second-coupling} shows that
$\beta_n=o((\log n)^{-A})$ for every fixed $A>0$. In particular,
with $A=(3d+2)/4$ and the definition of $\varepsilon(n)$, we obtain
\[
 \frac{(\log n)^{(d+2)/2}\beta_n}{\varepsilon(n)}
 =\frac{(\log n)^{(3d+2)/4}\beta_n}{(\log\log n)^d}
 \longrightarrow0.
\]
The same conclusion holds for $\beta_n$ and
$(\log n)^{(d+2)/4}\beta_n$, since both are bounded by
$(\log n)^{(d+2)/2}\beta_n$ for all sufficiently large $n$.
Thus both normalized errors and $\P(Y\ne Y')$ are
$o(\varepsilon(n))$.

Moreover, \eqref{eq:variance-to-sd} gives
\[
 \left|
 \frac{\sqrt{\var Y}}{\sqrt{\var Y'}}-1
 \right|
 \leq
 \frac{|\var Y-\var Y'|}{\var Y'}
 =o(\varepsilon(n)).
\]
Since $\varepsilon(n)\to0$, the ratio of standard deviations
belongs to $[1/2,3/2]$ for all sufficiently large $n$.
We may therefore apply \eqref{eq:comparison-standardized}, which yields
\[
 \normalerror(Y)
 \leq \normalerror(Y')+o(\varepsilon(n)),
\]
which is \eqref{eq:normal-second-transfer}.

Next, take $Y=G_d(K_n)$ and $Y'=G_d(K'_n)$, using the coupling
provided by Proposition~\ref{prop:first-coupling}.
That proposition gives
$\P(Y\ne Y')\leq p_n=O_d((\log n)^{-C_0})$.

By \eqref{eq:first-mean}--\eqref{eq:first-variance} and the variance
lower bound in Corollary~\ref{cor:binomial-variance},
\begin{align*}
 \frac{|\E Y-\E Y'|}{\sqrt{\var Y'}}
 &\leq C_d
 \frac{(\log n)^{-d/2-5}}{(\log n)^{(d-2)/4}}
 =C_d(\log n)^{-(3d+18)/4},\\
 \frac{|\var Y-\var Y'|}{\var Y'}
 &\leq C_d
 \frac{(\log n)^{-5}}{(\log n)^{(d-2)/2}}
 =C_d(\log n)^{-(d+8)/2}.
\end{align*}
These two errors and $p_n$ are $o(\varepsilon(n))$, since
\[
 \frac{3d+18}{4}>\frac{d-2}{4},
 \qquad
 \frac{d+8}{2}>\frac{d-2}{4},
 \qquad
 C_0=2d+10>\frac{d-2}{4}.
\]
Finally, \eqref{eq:variance-to-sd} gives
\[
 \left|\frac{\sqrt{\var Y}}{\sqrt{\var Y'}}-1\right|
 \leq\frac{|\var Y-\var Y'|}{\var Y'}
 =O_d((\log n)^{-(d+8)/2})
 =o(\varepsilon(n)).
\]
Since $\varepsilon(n)\to0$, this quantity is at most $1/2$ for all
sufficiently large $n$. Hence \eqref{eq:comparison-standardized},
with $\P(Y\ne Y')\leq p_n$, yields
\begin{align*}
 \normalerror(Y)
 &\leq\normalerror(Y')+p_n
 +C\frac{|\E Y-\E Y'|}{\sqrt{\var Y'}}\\
 &\quad+C\left|\frac{\sqrt{\var Y}}{\sqrt{\var Y'}}-1\right|\\
 &=\normalerror(Y')+o(\varepsilon(n)),
\end{align*}
which proves \eqref{eq:normal-first-transfer}.

\end{proof}

It remains to establish the required normal approximation in the
Poisson model. We now construct a local sum to which the dependency
graph theorem can be applied.

\section{Localization and the dependency graph}
\label{sec:graph}

The lattice count $G_d(\Pi_n)$ is a sum of the indicators
$\ind_{\{z\in\Pi_n\}}$, but each of them depends on the whole Poisson
configuration, so the independence of the process on disjoint regions
cannot be used directly. We therefore replace each indicator by a local
one. For each lattice point $z\in B(R)\setminus B(r)$, we form the convex
hull of $B(r)$ and the Poisson points in $B(z,\ell)$, where
$\ell=2\sqrt{R^2-r^2}=O_d(\sqrt{\log\log n})$. On the event
$B(r)\subset\Pi_n\subset B(R)$, this hull contains $z$ if and only if
$\Pi_n$ does.

The local indicators are defined for every realization of the
process. This distinction is important because conditioning on
the confinement event need not preserve the independence of the
restrictions to disjoint regions. We establish the dependency
property under the original Poisson law. Finally, we use arithmetic
estimates to bound the number of vertices and a packing argument
to bound the maximal degree.

\subsection{A deterministic localization lemma}

Suppose that $B(r)\subset\conv\mathcal X\subset B(R)$. To test
whether a point $z$ belongs to $\conv\mathcal X$, we shall keep
the points of $\mathcal X$ within distance $\ell$ of $z$ and replace
the remaining points by the entire inner ball $B(r)$. The following
lemma shows that this leaves the answer unchanged. The choice
$\ell=2\sqrt{R^2-r^2}$ comes from a simple geometric observation.
If two points of $B(R)$ are more than $\ell$ apart, their midpoint
lies in the interior of $B(r)$.

\medskip

\begin{lemma}\label{lem:localization}
Let $0<r<R$, let $\mathcal X\subset B(R)$ be finite, and assume
$B(r)\subset\conv \mathcal X$. Set $\ell=2\sqrt{R^2-r^2}$. For every
$z\in\R^d$,
\begin{equation}\label{eq:localization}
 z\in\conv \mathcal X
 \quad\Longleftrightarrow\quad
 z\in\conv\bigl(B(r)\cup(\mathcal X\cap B(z,\ell))\bigr).
\end{equation}
\end{lemma}

\begin{proof}
The convex set on the right is contained in $\conv \mathcal X$, proving one
implication. For the converse, take $z\in\conv\mathcal X$ and set
\[
 Q=\conv\bigl(B(r)\cup(\mathcal X\cap B(z,\ell))\bigr).
\]
Since $\mathcal X\subset B(R)$ and $B(R)$ is convex, we have
$z\in\conv\mathcal X\subset B(R)$. The set $Q$ is
compact, being the convex hull of a
compact ball and a finite set. Suppose $z\notin Q$. Strict separation
gives $\theta\in S^{d-1}$ such that
\[
 \langle z,\theta\rangle>
 \sup_{y\in Q}\langle y,\theta\rangle\geq r.
\]
Since $z\in\conv \mathcal X$, there is $x\in \mathcal X$ with
$\langle x,\theta\rangle\geq\langle z,\theta\rangle$. This $x$
cannot belong to $B(z,\ell)$, since it would then belong to $Q$ and
contradict strict separation. Thus $\norm{x-z}>\ell$.
Both $x$ and $z$ lie in $B(R)$, and the parallelogram identity implies
\[
 \norm*{\frac{x+z}{2}}^2
 =\frac{\norm{x}^2+\norm{z}^2}{2}-\frac{\norm{x-z}^2}{4}
 <R^2-\frac{\ell^2}{4}=r^2.
\]
On the other hand,
$\langle(x+z)/2,\theta\rangle>r$, so Cauchy--Schwarz gives
$\norm{(x+z)/2}>r$. This contradiction proves the other implication.
\end{proof}

\subsection{The localized count}
\label{subsec:localized-count}

Lattice points in $B(r)$ belong to $\Pi_n$ on the confinement event, so
we count them deterministically, and only the lattice points in $B(R)\setminus B(r)$ receive a local indicator. The sum of these
indicators and the deterministic count is the localized count $\xi$
below, and Lemma~\ref{lem:localization} shows that $\xi=G_d(\Pi_n)$ on
the confinement event.

\medskip

The Poisson process $X(n)$ from \eqref{eq:poisson-representation}
has intensity $n\Psi'$ and hull $\Pi_n$, where
$\Psi'(A)=\Psi(A\cap B(R))/\Psi(B(R))$.
The observation radius is $\ell=2\sqrt{R^2-r^2}$, as in
\eqref{eq:radii}. We recall from Lemma~\ref{lem:sandwich} that
\[
 B=\{B(r)\subset\Pi_n\subset B(R)\},\qquad
 \P(B^c)\leq\delta_n=C_d(\log n)^d e^{-c_d(\log n)^{3/2}}.
\]
The deterministic upper bound for a count in $B(R)$ is
$T=G_d(B(R))$.

Define the deterministic index set
\begin{equation}\label{eq:shell-index}
 \mathcal Z=\Z^d\cap\bigl(B(R)\setminus B(r)\bigr),
 \qquad m:=\#\mathcal Z.
\end{equation}
The set $\mathcal Z$ is nonempty for large $n$. Indeed, the critical
sphere $\norm{z}^2=m_n$, with $m_n$ chosen in
\eqref{eq:critical-radius}, lies between the radii $r$ and $R$ by
\eqref{eq:critical-scale}, and Lemma~\ref{lem:odd-sphere} guarantees
lattice points on that sphere. For $z\in\mathcal Z$, put
\begin{equation}\label{eq:local-indicator}
 \xi_z=
 \ind_{\{z\in\conv(B(r)\cup(X(n)\cap B(z,\ell)))\}},
\end{equation}
and
\begin{equation}\label{eq:localized-sum}
 \xi=G_d(B(r))+\sum_{z\in\mathcal Z}\xi_z.
\end{equation}
The indicator in \eqref{eq:local-indicator}
is defined whether or not $B$ occurs. Deterministically,
\begin{equation}\label{eq:localized-bounded}
 0\leq \xi\leq G_d(B(r))+m=T.
\end{equation}
The use of $B(R)\setminus B(r)$ assigns points on the inner sphere
to the deterministic term, so no point is counted twice.

Since $X(n)(\R^d)=n'<\infty$ almost surely, it suffices to consider
finite configurations. To see that $\xi_z$ depends only on the restriction of $X(n)$ to
$B(z,\ell)$, which is what Lemma~\ref{lem:dependency} needs, recall from
Subsection~\ref{subsec:measurability} that
$(u_j)_{j\geq1}$ is a deterministic sequence dense in $S^{d-1}$ and
\[
 H_j(z)=\{x\in\R^d:\langle x,u_j\rangle\geq\langle z,u_j\rangle\}.
\]
If $\langle z,u_j\rangle\leq r$, the point $ru_j\in B(r)$ already
belongs to $H_j(z)$. Thus these directions impose no condition
on the observed process points. Considering the remaining directions,
we obtain, for every finite configuration and every $z\in\mathcal Z$,
\begin{equation*}
 \{\xi_z=1\}
 =\bigcap_{\substack{j\geq1\\\langle z,u_j\rangle>r}}
   \{X(n)(B(z,\ell)\cap H_j(z))\geq1\}.
\end{equation*}
If $\xi_z=1$, taking scalar products in a convex combination representing
$z$ proves every condition on the right. Points of $B(r)$ have projection
at most $r$, so some observed point must belong to $H_j(z)$ whenever
$\langle z,u_j\rangle>r$.
If $\xi_z=0$, strict separation from the compact convex set in
\eqref{eq:local-indicator} gives a unit vector $u$ with
$\langle z,u\rangle>r$ and $\langle x,u\rangle<\langle z,u\rangle$
for every observed point $x\in X(n)\cap B(z,\ell)$.
These finitely many strict inequalities persist near $u$. Density then
provides a vector $u_j$ for which one of the required counts is zero.
This proves the identity.

Each set $B(z,\ell)\cap H_j(z)$ is a deterministic Borel subset of the
observation ball. Thus the countable intersection is measurable with
respect to the $\sigma$-field generated by the restriction of $X(n)$ to
$B(z,\ell)$. Since $\mathcal Z$ is finite, $\xi$ is also measurable.

\begin{lemma}\label{lem:localized-equality}
On $B$, $\xi=G_d(\Pi_n)$. In particular,
\begin{equation}\label{eq:localized-equality}
 \P(\xi\ne G_d(\Pi_n))\leq\delta_n.
\end{equation}
\end{lemma}

\begin{proof}
On the event $B$ all lattice points of $B(r)$ belong to $\Pi_n$
and none outside $B(R)$ do. For each $z\in\mathcal Z$,
Lemma~\ref{lem:localization}, applied to the configuration $X(n)$,
gives $\xi_z=\ind_{\{z\in\Pi_n\}}$. Hence
\begin{align*}
 G_d(\Pi_n)
 &=G_d(B(r))+\sum_{z\in\mathcal Z}\ind_{\{z\in\Pi_n\}}\\
 &=G_d(B(r))+\sum_{z\in\mathcal Z}\xi_z=\xi.
\end{align*}
Lemma~\ref{lem:sandwich} now gives
\[
 \P\bigl(\xi\ne G_d(\Pi_n)\bigr)\leq\P(B^c)\leq\delta_n.
\]
\end{proof}

\subsection{The dependency property}

Each variable $\xi_z$ depends only on the Poisson points in
$B(z,\ell)$. Thus collections of
indicators whose observation regions are disjoint are independent.
This suggests joining two lattice points exactly when their observation
balls can intersect.

\medskip

Join distinct vertices $z,w\in\mathcal Z$ when
$\norm{z-w}\leq2\ell$, equivalently when their observation balls
$B(z,\ell)$ and $B(w,\ell)$ intersect. Denote this graph by
$G$ and put
\begin{equation}\label{eq:degree-definition}
 D=1+\max_{z\in\mathcal Z}\deg_{G}(z).
\end{equation}
Thus every vertex has degree strictly less than $D$, as required
by Theorem~\ref{thm:rinott}.

\begin{lemma}\label{lem:dependency}
The graph $G$ is a dependency graph for
$(\xi_z)_{z\in\mathcal Z}$ under the unconditional law of
$X(n)$.
\end{lemma}

\begin{proof}
Let $V_1,V_2\subset\mathcal Z$ be disjoint vertex sets with no edge
between them. Then the Borel sets
\[
 U_1=\bigcup_{z\in V_1}B(z,\ell),\qquad
 U_2=\bigcup_{w\in V_2}B(w,\ell)
\]
are disjoint. The vector $(\xi_z)_{z\in V_1}$ is a measurable
function of the Poisson restriction to $U_1$, and the analogous vector
for $V_2$ is a function of the restriction to $U_2$.
The restriction theorem \cite[Theorem~5.2]{LastPenrose} gives
independence of the two restricted processes, and hence of the
two vectors. No disjointness of the balls within either collection
is required.
\end{proof}

\subsection{The number of vertices of the dependency graph}
Recall that $m=\#\mathcal Z$ counts the lattice points in
$B(R)\setminus B(r)$, which are the vertices of $G$. The bound
$m\leq G_d(B(R))$, combined with our degree and variance estimates,
is too large to yield the rate in \eqref{eq:main-clt} from
Theorem~\ref{thm:rinott}. We therefore count lattice points in the
shell $B(R)\setminus B(r)$ directly.
The resulting bound also follows, for $d\geq5$,
from the lattice-point count on spheres in
\cite[(2.2)]{BourgainRudnick}, and, for every
$d\geq4$, from the classical lattice-point
discrepancy estimates for balls
\cite{IKKN}.
For completeness, we provide a self-contained
elementary proof based on Jacobi's four-square
formula.

\begin{lemma}\label{lem:shell-count}
For all sufficiently large $n$,
\begin{equation}\label{eq:shell-count}
 m\leq C_d(\log n)^{(d-2)/2}\log\log n.
\end{equation}
\end{lemma}

\begin{proof}
Write $M=\ceil{R^2}$ and $H=R^2-r^2$. The width in squared norm
is given by
\[
 H=(R+r)(R-r)=(c_0+4)\log\log n,
\]
whereas the radial width $R-r$ tends to zero. We first bound sums
of $r_4(j)$ over intervals of length at most $H$, uniformly in
their position inside $[1,M]$. This uniformity will allow us to
fix the last $d-4$ coordinates and apply the bound to the resulting
intervals.

Let $J$ be any interval in $[1,M]$ of length at most $H$.
Using \eqref{eq:r4-upper} and the divisor identity
$\sum_{a\mid j}a=j\sum_{a\mid j}1/a$, we obtain
\begin{align*}
 \sum_{j\in J\cap\Z}r_4(j)
 &\leq8\sum_{j\in J\cap\Z}j\sum_{a\mid j}\frac1a\\
 &\leq8M\sum_{a=1}^M\frac1a
       \#\{j\in J\cap\Z:a\mid j\}\\
 &\leq8M\sum_{a=1}^M\frac1a\left(\frac{H}{a}+1\right)\\
 &\leq C M(H+\log M+1).
\end{align*}
The second inequality uses $j\leq M$ and then interchanges two
finite sums. For the third inequality, multiples of $a$ are spaced
by $a$, so an interval of length at most $H$ contains at most
$H/a+1$ of them. The last inequality follows from
$\sum_{a\geq1}a^{-2}<\infty$ and
$\sum_{a=1}^Ma^{-1}\leq1+\log M$.

Now write $z=(x,v)\in\Z^4\times\Z^{d-4}$ and fix $v$ with
$\norm{v}^2\leq R^2$. The condition
$(x,v)\in B(R)\setminus B(r)$ is equivalent to
\[
 r^2<\norm{x}^2+\norm{v}^2\leq R^2.
\]
Consequently, the allowed positive integer values of $\norm{x}^2$
lie in
\[
 (r^2-\norm{v}^2,\ R^2-\norm{v}^2]\cap[1,M].
\]
This set is empty or an interval of length at most $H$, since
the interval before intersection has length $R^2-r^2=H$.

For this fixed $v$, the preceding estimate bounds the number of
nonzero vectors $x\in\Z^4$ for which
$(x,v)\in B(R)\setminus B(r)$ by $C M(H+\log M+1)$.

The value $\norm{x}^2=0$ contributes at most $r_4(0)=1$ additional point for
each $v$.

Each coordinate of $v$ is an integer of absolute value at most
$\norm{v}\leq R\leq\sqrt M$, so there are at most
$(2\sqrt M+1)^{d-4}\leq C_dM^{(d-4)/2}$ choices of $v$ (only $1$
when $d=4$).
Thus
\[
 m\leq C_dM^{(d-4)/2}\bigl(M(H+\log M+1)+1\bigr).
\]
Since $M=O_d(\log n)$, $H=(c_0+4)\log\log n$ and $\log M=O_d(\log\log n)$, this is
\eqref{eq:shell-count}.
\end{proof}

\subsection{The degree of the dependency graph}

Our degree bound has the same order as the one in
\cite[Theorem~10.2]{BV}. For a ball of radius $2\ell$ centred at
a lattice point, the number of lattice points in the ball is of
order $\ell^d$. We gain one power of $\ell$ by using the fact that the neighbours
of a given vertex lie in a thin spherical shell. Near the vertex
the shell is contained in a slab of bounded width orthogonal to the
radial direction.

\begin{lemma}\label{lem:graph-degree}
For all sufficiently large $n$,
\begin{equation}\label{eq:graph-degree}
 D\leq C_d(\log\log n)^{(d-1)/2}.
\end{equation}
\end{lemma}

\begin{proof}
Fix $z\in\mathcal Z$ and put $u=z/\norm{z}$. The closed
neighbourhood of $z$ consists of all $w\in\mathcal Z$ with
$\norm{w-z}\leq2\ell$, including $z$ itself. To estimate its size,
we first bound the displacement of $w$ in the radial direction $u$.
Expanding $\norm{w}^2=\norm{z+(w-z)}^2$ gives
\[
 2\norm{z}\langle w-z,u\rangle
 =\norm{w}^2-\norm{z}^2-\norm{w-z}^2.
\]
Since $\norm{z}^2$ and $\norm{w}^2$ both lie in $(r^2,R^2]$, we have
\[
 |\langle w-z,u\rangle|
 \leq\frac{R^2-r^2+4\ell^2}{2r}
 =\frac{17(R^2-r^2)}{2r}=:a_n.
\]
By \eqref{eq:radii} and \eqref{eq:width},
$a_n=O_d(\log\log n/\sqrt{\log n})=o(1)$, uniformly in the
choice of $z$.

We now surround each of these lattice points $w$ by the ball
$B(w,1/3)$. The balls are pairwise disjoint, since distinct lattice
points have distance at least one. For each $x\in B(w,1/3)$,
the triangle inequality and the preceding estimate give
\[
 \norm{x-z}\leq2\ell+1/3,\qquad
 |\langle x-z,u\rangle|\leq a_n+1/3.
\]
Their union therefore lies in the intersection of $B(z,2\ell+1/3)$
with a slab of width $2(a_n+1/3)$. Every section of the ball by a
hyperplane orthogonal to $u$ has $(d-1)$-dimensional volume at most
$\kappa_{d-1}(2\ell+1/3)^{d-1}$. Integrating these sections over
the width of the slab yields
\[
 (1+\deg_G(z))\kappa_d3^{-d}
 \leq 2(a_n+1/3)\kappa_{d-1}(2\ell+1/3)^{d-1}.
\]
Since $a_n=o(1)$ and $\ell=O_d(\sqrt{\log\log n})$, taking the
maximum over $z\in\mathcal Z$ proves \eqref{eq:graph-degree}.
\end{proof}

\section{A central limit theorem for the localized sum}
\label{sec:localized-clt}

First we transfer the Poisson variance lower bound to the localized sum,
using their equality with high probability and their deterministic
bounds. We then apply Rinott's theorem with summands bounded by one.
The shell count controls the number of vertices, and the local packing
estimate controls one plus the maximal degree. These estimates also
give an upper bound for the variance. In the last subsection we
determine its order for $d\geq5$.

\subsection{The variance lower bound}

Recall that $\xi=G_d(B(r))+\sum_{z\in\mathcal Z}\xi_z$ is the localized
count, whose dependency graph $G$ has $m=\#\mathcal Z$ vertices and
degree parameter $D$. As before, $T=G_d(B(R))$ and $\delta_n$ is the
confinement error of Lemma~\ref{lem:sandwich}. We write
$\sigma^2=\var\xi$, with $\sigma\geq0$.

\begin{lemma}\label{lem:localized-variance}
For all sufficiently large $n$,
\begin{equation}\label{eq:localized-variance-comparison}
 |\sigma^2-\var G_d(\Pi_n)|\leq3T^2\delta_n,
\end{equation}
and
\begin{equation}\label{eq:localized-variance}
 \sigma^2\geq c_d(\log n)^{(d-2)/2}.
\end{equation}
\end{lemma}

\begin{proof}
Since the Poisson process is supported in $B(R)$, we have
$\Pi_n\subset B(R)$ and hence
\[
 0\leq G_d(\Pi_n)\leq G_d(B(R))=T.
\]
Also, each $\xi_z$ takes values in $\{0,1\}$, so
\[
 0\leq \xi
 =G_d(B(r))+\sum_{z\in\mathcal Z}\xi_z
 \leq G_d(B(r))+\#\mathcal Z
 =G_d(B(R))=T,
\]
where the last equality uses
$\mathcal Z=\Z^d\cap(B(R)\setminus B(r))$.

Both variables are defined from the same Poisson process.
By Lemma~\ref{lem:localized-equality}, they agree on
\[
 B=\{B(r)\subset\Pi_n\subset B(R)\}.
\]
Moreover, Lemma~\ref{lem:sandwich} gives
\[
 \P(B^c)\leq\delta_n
 =C_d(\log n)^d\exp(-c_d(\log n)^{3/2}).
\]
We may therefore apply
Lemma~\ref{lem:comparison} to $G_d(\Pi_n)$ and $\xi$.
Since $\sigma^2=\var\xi$, this yields
\[
 \bigl|\sigma^2-\var G_d(\Pi_n)\bigr|
 \leq3T^2\P(B^c)
 \leq3T^2\delta_n,
\]
which proves the first assertion.

We next compare this error with the lower bound for
$\var G_d(\Pi_n)$. By Lemma~\ref{lem:ball-count} and
\eqref{eq:radii},
\[
 T=G_d(B(R))
 \leq(2R+1)^d
 \leq C_d(\log n)^{d/2}.
\]
Combining this bound with the expression for $\delta_n$,
we obtain
\[
 3T^2\delta_n
 \leq C_d(\log n)^{2d}
       \exp(-c_d(\log n)^{3/2}).
\]
Consequently,
\[
 \frac{3T^2\delta_n}{(\log n)^{(d-2)/2}}
 \leq C_d(\log n)^{(3d+2)/2}
       \exp(-c_d(\log n)^{3/2})
 \longrightarrow0.
\]
Indeed, the expression on the right can be written as
\[
 C_d\exp\left(
 \frac{3d+2}{2}\log\log n-c_d(\log n)^{3/2}
 \right),
\]
whose exponent tends to $-\infty$.

By Proposition~\ref{prop:poisson-variance}, there is a
constant $b_d>0$, depending only on $d$, such that
\[
 \var G_d(\Pi_n)\geq b_d(\log n)^{(d-2)/2}
\]
for all sufficiently large $n$. The previous limit
ensures that, for all sufficiently large $n$,
\[
 3T^2\delta_n
 \leq\frac{b_d}{2}(\log n)^{(d-2)/2}.
\]
It follows that
\[
 \sigma^2
 \geq\var G_d(\Pi_n)-3T^2\delta_n
 \geq\frac{b_d}{2}(\log n)^{(d-2)/2},
\]
which proves the second assertion.

\end{proof}

\subsection{Normal approximation}

We now apply Rinott's theorem to $\sum_{z\in\mathcal Z}\xi_z$.
The number of summands, the degree parameter and the lower bound
for the variance enter the three terms of \eqref{eq:rinott}
with different powers. We keep track of these powers to see which
term determines the rate.

\begin{proposition}\label{prop:localized-clt}
For all sufficiently large $n$,
\begin{equation}\label{eq:localized-clt}
 \normalerror(\xi)\leq C_d(\log n)^{-(d-2)/4}(\log\log n)^d.
\end{equation}
\end{proposition}

\begin{proof}
Note that the deterministic term $G_d(B(r))$ disappears after centring. Each summand $\xi_z$ satisfies
$|\xi_z-\E\xi_z|\leq1$.
Lemma~\ref{lem:dependency} provides a dependency graph of maximal degree
strictly less than $D$. Theorem~\ref{thm:rinott}, applied with $M=1$, gives
\[
 \normalerror(\xi)
 \leq \frac{D}{\sigma\sqrt{2\pi}}
      +16\frac{\sqrt{m}\,D^{3/2}}{\sigma^2}
      +10\frac{mD^2}{\sigma^3}.
\]

Lemmas~\ref{lem:shell-count}, \ref{lem:graph-degree} and
\ref{lem:localized-variance} give
\[
 \begin{gathered}
 m\leq C_d(\log n)^{(d-2)/2}\log\log n,\\
 D\leq C_d(\log\log n)^{(d-1)/2},\qquad
 \sigma^2\geq c_d(\log n)^{(d-2)/2}.
 \end{gathered}
\]

The three terms in Rinott's bound can therefore be estimated separately. We obtain
\begin{align*}
 \frac{D}{\sigma}
 &\leq C_d(\log n)^{-(d-2)/4}
              (\log\log n)^{(d-1)/2},\\
 \frac{\sqrt{m}\,D^{3/2}}{\sigma^2}
 &\leq C_d
 \frac{(\log n)^{(d-2)/4}
       (\log\log n)^{1/2+3(d-1)/4}}
      {(\log n)^{(d-2)/2}}\\
 &=C_d(\log n)^{-(d-2)/4}
          (\log\log n)^{(3d-1)/4},\\
 \frac{mD^2}{\sigma^3}
 &\leq C_d
 \frac{(\log n)^{(d-2)/2}
       (\log\log n)^{1+(d-1)}}
      {(\log n)^{3(d-2)/4}}\\
 &=C_d(\log n)^{-(d-2)/4}
          (\log\log n)^d.
\end{align*}
For fixed $d\geq4$ and $\log\log n\geq1$, both $(d-1)/2$ and $(3d-1)/4$
are at most $d$. Thus the first two upper bounds can be absorbed into
the third upper bound, whose $\log\log n$ exponent is exactly $d$.
Summing the three bounds and increasing $C_d$ proves
\eqref{eq:localized-clt}.
\end{proof}

\subsection{An upper bound for the variance}

We first give an upper bound valid in every dimension $d\geq4$.
For this we use the same two estimates on the dependency graph as
in the proof of Proposition~\ref{prop:localized-clt}.

\begin{cor}[Upper variance bounds]\label{cor:upper-variance}
For all sufficiently large $n$,
\begin{equation}\label{eq:localized-variance-upper}
 \sigma^2\leq D\sum_{z\in\mathcal Z}\var(\xi_z)
 \leq\frac14mD
 \leq C_d(\log n)^{(d-2)/2} (\log\log n)^{(d+1)/2}.
\end{equation}
Moreover, for each $P_n\in\{K_n,K'_n,\Pi_n\}$,
\begin{equation}\label{eq:variance-upper-all}
 \var G_d(P_n)\leq C_d(\log n)^{(d-2)/2} (\log\log n)^{(d+1)/2}.
\end{equation}
\end{cor}

\begin{proof}
For a vertex $z$, let $\mathcal N[z]$ be its closed neighbourhood in
$G$, including $z$ itself. If $w\notin\mathcal N[z]$,
Lemma~\ref{lem:dependency} gives
$\cov(\xi_z,\xi_w)=0$. For all $z,w$,
Cauchy--Schwarz and the arithmetic--geometric mean inequality give
\[
 |\cov(\xi_z,\xi_w)|
 \leq\sqrt{\var(\xi_z)\var(\xi_w)}
 \leq\tfrac12\bigl(\var(\xi_z)+\var(\xi_w)\bigr).
\]
Since the non-random term in $\xi$ does not contribute to the variance,
\begin{align*}
 \sigma^2
 &=\sum_{z\in\mathcal Z}\sum_{w\in\mathcal N[z]}\cov(\xi_z,\xi_w)\\
 &\leq\frac12\sum_{z\in\mathcal Z}\sum_{w\in\mathcal N[z]}
       \bigl(\var(\xi_z)+\var(\xi_w)\bigr)\\
 &=\sum_{z\in\mathcal Z}\#\mathcal N[z]\,\var(\xi_z)
 \leq D\sum_{z\in\mathcal Z}\var(\xi_z)
 \leq\tfrac14mD.
\end{align*}
The double sum is over ordered pairs and includes the diagonal.
Its symmetry gives the second equality, and the last inequality uses
$\var(\xi_z)\leq1/4$ for Bernoulli variables.
Lemmas~\ref{lem:shell-count} and
\ref{lem:graph-degree} now imply \eqref{eq:localized-variance-upper},
because $1+(d-1)/2=(d+1)/2$.

To transfer this estimate to the three polytope models, we use
\eqref{eq:localized-variance-comparison}, \eqref{eq:second-variance}
and \eqref{eq:first-variance}. They give, successively,
\begin{align*}
 \bigl|\var G_d(\Pi_n)-\sigma^2\bigr|
 &\leq3T^2\delta_n,\\
 \bigl|\var G_d(K'_n)-\sigma^2\bigr|
 &\leq3T^2(\delta_n+\beta_n),\\
 \bigl|\var G_d(K_n)-\sigma^2\bigr|
 &\leq3T^2(\delta_n+\beta_n)+C_d(\log n)^{-5}.
\end{align*}
Since $T=O_d((\log n)^{d/2})$ and both $\delta_n$ and $\beta_n$ are
$o((\log n)^{-A})$ for every fixed $A>0$, we obtain
\begin{equation}\label{eq:variance-transfer}
 \var G_d(P_n)=\sigma^2+o(1)
 \qquad\text{for }P_n\in\{K_n,K'_n,\Pi_n\}.
\end{equation}
Together with \eqref{eq:localized-variance-upper} this proves
\eqref{eq:variance-upper-all}.
\end{proof}

\subsection{The order of the variance in dimensions five and higher}
\label{subsec:sharp-variance}

In the proof of Corollary~\ref{cor:upper-variance} we estimated the
variance of each $\xi_z$ by $1/4$ and the number of neighbours of
each $z$ by the maximal degree of $G$. We shall now use the position
of the lattice points in the shell to improve the resulting bound.
The argument used in Lemma~\ref{lem:critical-inclusion} on the critical
sphere also gives an upper bound for $\var(\xi_z)$ which decays
exponentially in $\bigl|\norm{z}^2-m_n\bigr|$. To bound the sum of the
covariances, we count pairs of neighbouring points directly. Once the
squared norms of $z$ and $w$ and the difference $w-z\ne0$ are fixed,
$z$ lies in the intersection of a sphere and a hyperplane. This extra
restriction will allow us to show that the covariances of distinct
indicators contribute only a term of smaller order to the variance.

\begin{cor}\label{cor:sharp-variance}
For every fixed integer $d\geq5$, we have
\[
 \var G_d(K_n)\asymp_d(\log n)^{(d-2)/2}.
\]
\end{cor}

\begin{proof}
The lower bound is given by Corollary~\ref{cor:binomial-variance}.
In view of \eqref{eq:variance-transfer} and $R^2/\log n\to2$,
it remains to prove that $\sigma^2=O_d(R^{d-2})$. We write
\[
 \sigma^2
 =\sum_{z\in\mathcal Z}\var(\xi_z)
  +\sum_{\substack{z,w\in\mathcal Z\\z\ne w}}\cov(\xi_z,\xi_w)
\]
and estimate the two sums separately.

\medskip
\noindent\emph{The diagonal terms.}
Recall the choice of $m_n$ and $\tau=\sqrt{m_n}$ in
\eqref{eq:critical-radius}. We claim that, for every $z\in\mathcal Z$,
\begin{equation}\label{eq:individual-variance}
 \var(\xi_z)\leq C_d\exp\left(-\tfrac12\bigl|\norm{z}^2-m_n\bigr|\right).
\end{equation}
To see this, write $z=tu$ with $u\in S^{d-1}$, $r<t\leq R$, and put
$j=t^2$. The quantity governing the two estimates in the proof of
Lemma~\ref{lem:critical-inclusion} is now
\[
 \frac{ne^{-t^2/2}}{t}
 =\frac{ne^{-m_n/2}}{\tau}\,\frac{\tau}{t}\,e^{(m_n-j)/2}
 \asymp_d e^{(m_n-j)/2}.
\]
Here we used \eqref{eq:critical-scale} and the fact that
$r/R\leq\tau/t\leq R/r$, where $R/r\to1$.

Suppose first that $j\geq m_n$. Since $t>r$, the half-space
$H_z=\{x\in\R^d:\langle x,u\rangle\geq t\}$ is disjoint from $B(r)$.
Consequently, if $\xi_z=1$, at least one of the Poisson points in
$B(z,\ell)$ belongs to $H_z$. By \eqref{eq:projection-tail} and
$\Psi(B(R))\geq1/2$,
\[
 \P(\xi_z=1)\leq\P\bigl(X(n)(H_z)\geq1\bigr)
 \leq n\Psi'(H_z)
 \leq C_d\frac{ne^{-t^2/2}}{t}
 \leq C_d e^{-(j-m_n)/2}.
\]

Suppose now that $j<m_n$. We use the simplex from the proof of
Lemma~\ref{lem:critical-inclusion}, with $t$ in place of $\tau$.
More precisely, for the balls $B(p_i,\zeta_d)$ in $u^\perp\times\R$
chosen there, we put
\[
 T_z(y,s)=z+y+\frac{s}{t}u,\qquad
 A_i=T_z\bigl(B(p_i,\zeta_d)\bigr),\quad i=0,\ldots,d.
\]
As before, any choice of one point from each $A_i$ gives a simplex
containing $z$. Since we are dealing with the local indicator
$\xi_z$, we also need the sets $A_i$ to lie in $B(z,\ell)$.

For $x=T_z(y,s)\in A_i$, the bound $\norm{y}+|s|\leq C_d$ gives
\[
 \norm{x-z}\leq C_d,\qquad
 \norm{x}^2=j+2s+\frac{s^2}{t^2}+\norm{y}^2\leq j+C_d.
\]
Since $\ell\to\infty$ and $R^2-m_n\to\infty$, it follows that
$A_i\subset B(z,\ell)\cap B(R)$ for all sufficiently large $n$,
uniformly in $z$ with $j<m_n$. Moreover, the Jacobian of $T_z$ has
absolute value $1/t$. Thus $\vol_d(A_i)=\kappa_d\zeta_d^d/t$ and
\[
 n\Psi'(A_i)\geq n\Psi(A_i)
 \geq c_d n e^{-j/2}\vol_d(A_i)
 \geq c_d e^{(m_n-j)/2}.
\]
If $\xi_z=0$, at least one of these sets contains no point of $X(n)$.
By the union bound,
\[
 \P(\xi_z=0)
 \leq\sum_{i=0}^d e^{-n\Psi'(A_i)}
 \leq(d+1)\exp\bigl(-c_d e^{(m_n-j)/2}\bigr)
 \leq C_d e^{-(m_n-j)/2},
\]
where the last inequality follows from $e^{-x}\leq1/x$ for $x>0$.
This proves \eqref{eq:individual-variance}, since
$\var(\xi_z)=\P(\xi_z=1)\P(\xi_z=0)$.

For $d\geq5$ we have, by \cite[(2.2)]{BourgainRudnick},
\[
 r_d(j)\leq C_d j^{(d-2)/2}\qquad\text{for every integer }j\geq1.
\]
Summing
\eqref{eq:individual-variance} over the spheres in the shell gives
\begin{align*}
 \sum_{z\in\mathcal Z}\var(\xi_z)
 &\leq C_d\sum_{r^2<j\leq R^2} r_d(j)e^{-|j-m_n|/2}\\
 &\leq C_d R^{d-2}\sum_{k\in\Z}e^{-|k|/2}
 \leq C_d R^{d-2}.
\end{align*}

\medskip
\noindent\emph{The off-diagonal terms.}
By Lemma~\ref{lem:dependency}, $\cov(\xi_z,\xi_w)=0$ whenever
$\norm{z-w}>2\ell$. We therefore count the ordered pairs
$z,w\in\mathcal Z$ with $0<\norm{z-w}\leq2\ell$. As in the proof of
Lemma~\ref{lem:shell-count}, put $H=R^2-r^2$. For each such pair,
write
\[
 a=\norm{z}^2,\qquad b=\norm{w}^2,\qquad v=w-z.
\]
There are at most $H+1$ choices for each of the integers $a$ and $b$.
As $v\in\Z^d$ and $\norm{v}\leq2\ell=4\sqrt H$, there are at most
$C_d H^{d/2}$ choices for $v$.

Fix $a,b$ and $v\ne0$. Since $w=z+v$, it suffices to count the
solutions $z\in\Z^d$ of
\[
 \norm{z}^2=a,\qquad 2\langle z,v\rangle=b-a-\norm{v}^2.
\]
After a permutation of the coordinates we may assume that $v_1\ne0$.
Fix $z_4,\ldots,z_d$, for which there are at most $(2R+1)^{d-3}$
choices. If $z_4^2+\cdots+z_d^2>a$, there is no solution.
Otherwise, the first equation restricts $(z_1,z_2,z_3)$ to a sphere
of radius at most $R$ in $\R^3$. Since $v_1\ne0$, the second
equation defines a plane. Its intersection with the sphere is empty,
a single point or a circle of radius $\rho\leq R$.

For completeness, we show that any circle of radius $\rho>0$ in
$\R^3$ contains at most $C(1+\rho^{2/3})$ points of $\Z^3$.
Indeed, three distinct lattice points on the circle span a triangle
of area at least $1/2$, since the cross product of two side vectors
is a nonzero integer vector. On the other hand, if the three points
lie on an arc of length at most $\rho^{1/3}$, each side length is at
most $\rho^{1/3}$. As the area of a triangle is the product of its
side lengths divided by four times its circumradius, the area would
be at most $\rho/(4\rho)=1/4$. Thus each such arc contains at most
two lattice points. Dividing the circle into $\ceil{2\pi\rho^{2/3}}$
arcs of equal length gives the asserted bound.

Multiplying by the number of choices for $z_4,\ldots,z_d$ and for
$a,b,v$, and using $|\cov(\xi_z,\xi_w)|\leq1/4$, we obtain
\begin{equation}\label{eq:off-diagonal}
 \sum_{\substack{z,w\in\mathcal Z\\z\ne w}}
 |\cov(\xi_z,\xi_w)|
 \leq C_d H^{d/2+2} R^{d-3}(1+R^{2/3})
 =o(R^{d-2}).
\end{equation}
Indeed, $H=(c_0+4)\log\log n=O_d(\log R)$, so that after division
by $R^{d-2}$ the right-hand side is
$O_d((\log R)^{d/2+2}R^{-1/3})$. Together with the estimate for the
diagonal terms, this proves the upper bound.
\end{proof}

\section{Return to the original model and completion of the proof}
\label{sec:completion}

We first transfer the local normal approximation to the Poisson lattice
count. The two couplings then give the CLT for the original Gaussian
polytope, and the expectation and variance estimates complete the main
theorem.

\subsection{Removing the localization}
\label{sec:remove-localization}

The final comparison uses the equality of the localized sum $\xi$
and the Poisson lattice count on the confinement event $B$ of
\eqref{eq:good-event}. Its complement has probability at most
$\delta_n$ by Lemma~\ref{lem:sandwich}. As before, we write
$\sigma^2=\var\xi$ and use the deterministic bound $T=G_d(B(R))$
for both variables. We shall see that the error introduced by removing
the localization is negligible compared with the rate
$\varepsilon(n)=(\log n)^{-(d-2)/4}(\log\log n)^d$.

\begin{proposition}[CLT in the truncated Poisson model]
\label{prop:poisson-clt}
For all sufficiently large $n$,
\begin{equation}\label{eq:poisson-clt}
 \normalerror(G_d(\Pi_n))\leq C_d(\log n)^{-(d-2)/4}(\log\log n)^d.
\end{equation}
\end{proposition}

\begin{proof}
Set $Y=G_d(\Pi_n)$ and $Y'=\xi$. By
Lemma~\ref{lem:localized-equality} and
\eqref{eq:comparison-cdf}--\eqref{eq:comparison-bounded} of
Lemma~\ref{lem:comparison},
\[
 \sup_s|\P(Y\leq s)-\P(Y'\leq s)|\leq\delta_n,
 \qquad |\E Y-\E Y'|\leq T\delta_n.
\]
The variance error is bounded by $3T^2\delta_n$ as in
\eqref{eq:localized-variance-comparison}.
Since $\sigma^2\geq c_d(\log n)^{(d-2)/2}$ and
$T=O_d((\log n)^{d/2})$, the normalized mean and variance errors obey
\[
 \frac{|\E Y-\E Y'|}{\sigma}
 \leq C_d(\log n)^{(d+2)/4}\delta_n,
 \qquad
 \frac{|\var Y-\sigma^2|}{\sigma^2}
 \leq C_d(\log n)^{(d+2)/2}\delta_n.
\]

Both variances are positive by
Proposition~\ref{prop:poisson-variance} and
Lemma~\ref{lem:localized-variance}. By
\eqref{eq:variance-to-sd},
\[
 \left|\frac{\sqrt{\var Y}}{\sigma}-1\right|
 \leq\frac{|\var Y-\sigma^2|}{\sigma^2}
 \longrightarrow0.
\]
Hence $\sqrt{\var Y}/\sigma\in[1/2,3/2]$ for all sufficiently
large $n$. Applying \eqref{eq:comparison-standardized} and using
the bounds above gives
\begin{align*}
 \normalerror(Y)
 &\leq \normalerror(\xi)+\delta_n
       +C\frac{|\E Y-\E\xi|}{\sigma}
       +C\frac{|\var Y-\sigma^2|}{\sigma^2}\\
 &\leq \normalerror(\xi)
       +C_d(\log n)^{(d+2)/2}\delta_n.
\end{align*}
To compare the additional term with the target rate, we substitute
the definitions of $\delta_n$ and $\varepsilon(n)$, and obtain
\[
 \frac{(\log n)^{(d+2)/2}\delta_n}{\varepsilon(n)}
 =C_d\frac{(\log n)^{(7d+2)/4}}{(\log\log n)^d}
       \exp(-c_d(\log n)^{3/2})
 \longrightarrow0.
\]
Thus the additional term is $o(\varepsilon(n))$. Together with
Proposition~\ref{prop:localized-clt}, this yields
\[
 \normalerror(Y)\leq C_d\varepsilon(n),
\]
which is \eqref{eq:poisson-clt}.
\end{proof}

\subsection{Completion of the proof}
\label{subsec:completion-proof}

We apply the two couplings in reverse order, first returning to a
fixed number of truncated points and then to the original Gaussian
sample. To see the effect of all three comparisons on the normalization,
we collect the estimates from the proof of
Proposition~\ref{prop:poisson-clt} and that of
Corollary~\ref{cor:normal-transfers}. Write $L=\log n$ in the following
table. Each entry in the last three columns is an upper bound up to
a constant depending only on $d$.
\[
 \renewcommand{\arraystretch}{1.45}
 \begin{array}{@{}llccc@{}}
 \hline\noalign{\vskip 4pt}
 Y & Y' & \P(Y\ne Y') &
 \dfrac{|\E Y-\E Y'|}{\sqrt{\var Y'}} &
 \dfrac{|\var Y-\var Y'|}{\var Y'} \\[5pt]
 \hline\noalign{\vskip 1pt}
 G_d(\Pi_n) & \xi         & \delta_n & L^{(d+2)/4}\delta_n & L^{(d+2)/2}\delta_n \\
 G_d(K'_n)  & G_d(\Pi_n) & \beta_n  & L^{(d+2)/4}\beta_n  & L^{(d+2)/2}\beta_n \\
 G_d(K_n)   & G_d(K'_n)  & p_n      & L^{-(3d+18)/4}       & L^{-(d+8)/2} \\
 \noalign{\vskip 2pt}\hline
 \end{array}
\]
In each row, $Y'$ is the variable for which we already have a normal
approximation. All three errors are $o(\varepsilon(n))$, and the
last column controls the relative change in the standard deviation
by \eqref{eq:variance-to-sd}. Thus we can pass from $Y'$ to $Y$ in
each step while using the mean and variance of $Y$ itself.

\begin{proof}[Proof of Theorem~\ref{thm:main}]
Proposition~\ref{prop:poisson-clt} gives
$\normalerror(G_d(\Pi_n))\leq C_d\varepsilon(n)$.
The first inequality in Corollary~\ref{cor:normal-transfers} transfers
this estimate to the truncated binomial polytope and gives
\[
 \normalerror(G_d(K'_n))
 \leq\normalerror(G_d(\Pi_n))+o(\varepsilon(n))
 \leq C_d\varepsilon(n).
\]
The second inequality in that corollary then yields
\[
 \normalerror(G_d(K_n))
 \leq\normalerror(G_d(K'_n))+o(\varepsilon(n))
 \leq C_d\varepsilon(n),
\]
after increasing the constant. This proves \eqref{eq:main-clt} with the
mean and variance of the original lattice count.
For $d\geq5$, \eqref{eq:main-variance} follows from
Corollary~\ref{cor:sharp-variance}. For $d=4$ we use the lower bound
in Corollary~\ref{cor:binomial-variance} and the upper bound in
Corollary~\ref{cor:upper-variance}. Finally, \eqref{eq:main-mean}
follows from Proposition~\ref{prop:expectation}.
The error $\varepsilon(n)$ tends to zero, so convergence to the standard
Gaussian follows.
\end{proof}

\begin{remark}[Dimensions two and three]
The proofs of Lemmas~\ref{lem:odd-sphere} and
\ref{lem:shell-count} use $d\geq4$.
An extension to dimensions two and three would require
different arithmetic estimates for lattice points on spheres
and in thin spherical shells. The geometric localization in
Lemma~\ref{lem:localization} and the two coupling constructions
provide the same starting point in the lower dimensions.

The lower bound of Lemma~\ref{lem:odd-sphere} cannot hold for
every positive odd integer when $d=2,3$. Indeed, squares are
congruent to $0$ or $1$ modulo $4$, and to $0$, $1$ or $4$
modulo $8$. Consequently, for $j=0,1,2,\ldots$,
\[
 r_2(4j+3)=0,\qquad r_3(8j+7)=0.
\]
The shell-count proof also relies on splitting off four
coordinates, through $\Z^d=\Z^4\times\Z^{d-4}$.
Thus an extension would have to replace these two arithmetic
arguments. In dimension three one could try to select the squared
radius in a different residue class and use bounds for representations
by three squares. In dimension two, even estimates of the same
orders as in our argument would not suffice, since the right-hand
side of \eqref{eq:main-clt} would be $C_2(\log\log n)^2$, which does
not tend to zero.
\end{remark}

\begin{remark}[Arithmetic fluctuations of the variance]\label{rem:variance-four}
The only place in the proof of Corollary~\ref{cor:sharp-variance}
where we use $d\geq5$ is the upper bound for $r_d(j)$ in the sum of
the individual variances. In dimension four, Jacobi's formula shows
that $r_4(j)/j$ is unbounded, even if we restrict ourselves to odd
integers $j$. We shall see that this already precludes a uniform
upper bound of order $\log n$ for $\var G_4(K_n)$.

In fact, for some $c>0$ and some sequence $n_J\to\infty$,
we have, for all sufficiently large $J$,
\[
 \var G_4(K_{n_J})\geq c\,(\log n_J)\log\log\log n_J.
\]
We give the deduction, since it shows how an unusually large number
of lattice points on just one sphere affects the variance.

Before applying the lower bound for $r_d(m_n)$, the proof of
Proposition~\ref{prop:poisson-variance} gives
\[
 \var G_4(\Pi_n)\geq c\,r_4(m_n).
\]
For a positive odd integer $m$, Jacobi's formula
\eqref{eq:jacobi} reads
\[
 r_4(m)=8\sum_{a\mid m}a
       =8m\sum_{a\mid m}\frac1a,
\]
where the last identity pairs each divisor $a$ with $m/a$. For the maximal order of this divisor sum over odd integers, see \cite[Theorem~4.1(3)]{CLMS}.
Choose
\[
 M_J=\prod_{j=1}^J(2j-1),\qquad J\geq1.
\]
Every $2j-1$ with $1\leq j\leq J$ divides $M_J$, and hence
\[
 \sum_{a\mid M_J}\frac1a
 \geq\sum_{j=1}^J\frac1{2j-1}\longrightarrow\infty.
\]

To relate these integers to the radii used in the variance bound,
put $f(t)=2\log t-\log\log t$ for $t\geq3$.
This function is increasing and unbounded, with
\[
 0<f'(t)=\frac{2-1/\log t}{t}<\frac2t.
\]
For each $J$, let $n_J\geq3$ be the least integer satisfying
$f(n_J)\geq M_J$. Since $M_J\to\infty$, also $n_J\to\infty$.
For all sufficiently large $J$, minimality gives
\[
 f(n_J-1)<M_J\leq f(n_J).
\]
The mean value theorem and the derivative bound therefore yield
\[
 0\leq f(n_J)-M_J
 <f(n_J)-f(n_J-1)
 \leq\frac{2}{n_J-1}<1.
\]
Thus $f(n_J)\in[M_J,M_J+1)$. Every other odd integer is at least
two away from $M_J$, so its distance from $f(n_J)$ is greater
than one. Hence $M_J$ is the unique odd integer satisfying
\eqref{eq:critical-radius} at $n=n_J$, and $m_{n_J}=M_J$.
Moreover, the same estimate gives
\[
 M_J=2\log n_J-\log\log n_J+O(1),
\]
and consequently
\[
 \frac{M_J}{\log n_J}
 =2-\frac{\log\log n_J}{\log n_J}
   +O\!\left(\frac1{\log n_J}\right)
 \longrightarrow2.
\]

It remains to transfer the variance lower bound from $\Pi_n$
to $K_n$. In dimension four,
$T=G_4(B(R))=O((\log n)^2)$.
Recall that $\beta_n$ bounds $\P(K'_n\ne\Pi_n)$ in
Proposition~\ref{prop:second-coupling}. Combining the variance
comparisons in that proposition and
Proposition~\ref{prop:first-coupling} gives
\begin{align*}
 \bigl|\var G_4(K_n)-\var G_4(\Pi_n)\bigr|
 &\leq C(\log n)^{-5}+3T^2\beta_n\\
 &\leq C(\log n)^{-5}+C(\log n)^4\beta_n
 =o(1).
\end{align*}
Here $(\log n)^4\beta_n\to0$ by
Proposition~\ref{prop:second-coupling}.
Using $m_{n_J}=M_J$ in the Poisson variance lower bound and
then applying Jacobi's formula, we obtain
\begin{align*}
 \frac{\var G_4(K_{n_J})}{\log n_J}
 &\geq c\,\frac{r_4(M_J)}{\log n_J}-o(1)\\
 &=8c\,\frac{M_J}{\log n_J}
          \sum_{a\mid M_J}\frac1a-o(1)\\
 &\geq8c\,\frac{M_J}{\log n_J}
          \sum_{j=1}^J\frac1{2j-1}-o(1).
\end{align*}
To express the last bound in terms of the sample size, observe that
\[
 \sum_{j=1}^J\frac1{2j-1}
 \geq\frac12\sum_{j=1}^J\frac1j\geq\frac12\log(J+1).
\]
On the other hand, $M_J\leq(2J)^J$ and $M_J/\log n_J\to2$ give
\[
 \log\log\log n_J
 =\log\log M_J+o(1)
 \leq\log J+\log\log(2J)+o(1).
\]
It follows that the odd harmonic sum is bounded below by a positive
constant times $\log\log\log n_J$ for all sufficiently large $J$.
Since $M_J/\log n_J\to2$, this proves the claimed lower bound and, 
in particular,
\[
 \limsup_{n\to\infty}\frac{\var G_4(K_n)}{\log n}=\infty.
\]

For $d\geq5$, Corollary~\ref{cor:sharp-variance} gives the order of
the variance. It is natural to ask whether the quotient
\[
 \frac{\var G_d(K_n)}{(\log n)^{(d-2)/2}}
\]
converges as $n\to\infty$. In view of \eqref{eq:variance-transfer}
and \eqref{eq:off-diagonal}, we may replace the numerator by
$\sum_{z\in\mathcal Z}\var(\xi_z)$ without affecting convergence or
the value of the limit. By rotational invariance, each sphere of
squared radius $j$ in the shell contributes $r_d(j)$ identical terms
to this sum. Thus the question is how the variation of $r_d(j)$
near $m_n$ affects the normalized sum.
\end{remark}

\medskip
\noindent\textbf{Acknowledgement.}
The first author is supported by Projects PID2022-137294NB-I00 and
PID2025-169474NB-C22 funded by MICIU/AEI/10.13039/501100011033/ and by
DGA Project E48\_26R. Both authors were also supported by the Deutsche
Forschungs\-gemeinschaft (DFG, German Research Foundation),
project number~516672205.

\medskip
\noindent\textbf{AI statement.}
The results of this paper were obtained without AI assistance while the first author was pursuing his PhD under the supervision of the second author.
The authors used AI to check and revise the manuscript.

\makeatletter
\renewcommand{\@defaultbiblabelstyle}[1]{[#1]}
\makeatother
\bibliographystyle{amsplain}
\bibliography{Gaussian_Lattice_Polytopes}

\end{document}